\documentclass[11pt]{amsart}

\usepackage[scale=.76]{geometry}
\usepackage{amsmath,amssymb,amsthm}
\usepackage[shortlabels]{enumitem}
\usepackage[T1]{fontenc}
\usepackage[utf8]{inputenc}
\usepackage{booktabs}
\usepackage[colorlinks=true,linkcolor=blue,citecolor=blue,urlcolor=blue]{hyperref}

\newtheorem{thm}{Theorem}[section]
\newtheorem{lem}[thm]{Lemma}
\newtheorem{prop}[thm]{Proposition}
\newtheorem{cor}[thm]{Corollary}

\newtheorem*{thmA}{Theorem A}
\newtheorem*{thmB}{Theorem B}
\newtheorem*{thmBp}{Theorem B$'$}
\newtheorem*{thmC}{Theorem C}
\newtheorem*{thmD}{Theorem D}
\newtheorem*{thmE}{Theorem E}

\theoremstyle{definition}
\newtheorem{defi}[thm]{Definition}
\newtheorem{exam}[thm]{Example}
\newtheorem{rem}[thm]{Remark}
\newtheorem{question}[thm]{Question}

\numberwithin{equation}{section}
\makeatletter\let\c@equation\c@thm\makeatother

\newcommand{\Z}{\mathbb Z}
\newcommand{\Q}{\mathbb Q}
\newcommand{\R}{\mathbb R}
\newcommand{\CC}{\mathbb C}
\newcommand{\bQ}{\overline{\mathbb Q}}
\renewcommand{\P}{\mathbb P}
\newcommand{\w}{\mathfrak q}
\newcommand{\x}{\mathbf x}
\newcommand{\rr}{\mathbf r}
\newcommand{\PH}{P^{\mathrm H}}
\newcommand{\PS}{P^{\mathrm S}}
\newcommand{\GH}{G^{\mathrm H}}
\newcommand{\GS}{G^{\mathrm S}}
\newcommand{\qmax}{q_{\max}}
\DeclareMathOperator{\rad}{rad}
\DeclareMathOperator{\wabc}{wABC}

\begin{document}

\title[Gains on weighted projective lines]{Approximation and power gains on weighted projective lines}

\author{Sajad  Salami}
\address{Institute of Mathematics, Statistics and Computing, Rio de Janeiro State University, Maracan\~a, Rio de Janeiro, 20950-000, RJ, Brazil}
\email{Sajad.salami@ime.uerj.br}



\begin{abstract}
	Let $\mathfrak{q}=(q_0,q_1)$ be coprime weights, $L=q_0q_1$, and $F=r_1x_0^{q_1}-r_0x_1^{q_0}$ for coprime integers $x_0,x_1$ and a rational target $[r_0:r_1]$. For $r_0=r_1=1$, the inequality $|F|\gg|\mathbf{x}|_{\mathfrak{q}}^{L-q_0-q_1-\epsilon}$ on integral points of the weighted projective line $\mathbb{P}^1_{\mathfrak{q}}$ is the coprime case of the Lang--Waldschmidt conjecture, and for $\mathfrak{q}=(2,3)$ the weak Hall conjecture. Splitting the quality of $(x_0^{q_1},x_1^{q_0},F)$ into approximation and power gains as M\"uller and Taktikos do, we prove that this inequality is equivalent to an asymptotic bound on the approximation gain for every target, find the exact range of exponents for its graded versions, and study the set of limits of approximation gains. A homogeneous Danilov identity and continued fractions give every exponent $c\in[1/2,3)$ as $|x_0^3-x_1^2|\asymp x_0^c$ on coprime pairs; hence, under the $abc$ conjecture, the limit set for $y^2=x^3+k$ is $[6/11,1]$. For general weights, the identities of Danilov and of Beukers and Stewart, made coprime and given an extra parameter, yield an explicit interval of limits. We bound the gains of Frey pairs and show that extremal weighted pairs over function fields have power gain $1$. For $x^5-y^2$, where the exponent $3/2$ allowed by the $abc$ conjecture is not known to be attained, a binary-form family attaining it must come from a Belyi map over $\mathbb{Q}$ whose two points of highest ramification are conjugate over a real quadratic field; no such map exists in the smallest degree, so no binary-form family of degree at most $3$ beats the known exponent $5/3$. This structure is forced for all weights, and we exclude it in the smallest cases for the weights $(3,5)$ and $(2,7)$.
\end{abstract}

\maketitle

\section{Introduction}\label{sec:intro}

Let $\w=(q_0,q_1)$ be a pair of coprime positive integers and put $L=q_0q_1$. The weighted Veronese map
\[
\Phi\colon\P^1_{\w}\to\P^1,\qquad[x_0:x_1]_{\w}\mapsto[x_0^{q_1}:x_1^{q_0}],
\]
identifies the weighted projective line with $\P^1$, and transports Roth's theorem to the weighted setting with the exponent $2L$, which is optimal on the full set of rational weighted orbits \cite{Sal26}. For integral points, that is, orbits represented by coprime integers $x_0,x_1$, the numerator and denominator of $\Phi([x_0:x_1]_{\w})$ are perfect powers, and the expected exponent drops to $q_0+q_1$. For a rational target $[r_0:r_1]$ with $r_0r_1\ne0$ this is the Hall-type inequality
\begin{equation}\label{eq:hall}
|r_1x_0^{q_1}-r_0x_1^{q_0}|\gg_\epsilon|\x|_{\w}^{L-q_0-q_1-\epsilon},\qquad|\x|_{\w}=\max\{|x_0|^{1/q_0},|x_1|^{1/q_1}\},
\end{equation}
for coprime $\x=(x_0,x_1)$ with nonzero left-hand side. It follows from the $abc$ conjecture. For $r_0=r_1=1$ it is the coprime case of the conjecture of Lang and Waldschmidt on neighboring powers, $|x^p-y^q|\gg_\epsilon\max\{x^p,y^q\}^{1-1/p-1/q-\epsilon}$ \cite[Introduction to Chapters X and XI]{Lan78}, \cite[Conjecture 2.6]{Wal04}, and for $\w=(2,3)$ it is the coprime case of the weak form of Hall's conjecture \cite{Hal71}. Beukers and Stewart conjectured that the exponent $1-1/p-1/q$ cannot be improved for any coprime pair $(p,q)$ \cite[Conjectures 1.1 and 1.2]{BS10}. As far as we know, this has been proved only for $\{p,q\}=\{2,3\}$, where it follows from Danilov's construction \cite{Dan82, Elk00}.

A different point of view on the same objects comes from the decomposition of the quality of an $abc$ triple proposed by Müller and Taktikos \cite{MT26} and developed by de Weger \cite{dW26} and by Laniewski and Müller \cite{LM26a, LM26b}. One chooses a positive integer $P$ that divides the product of the three terms and has the same prime factors, and writes the quality $\log c/\log\rad(abc)$ as the product of the approximation gain $\log c/\log P$ and the power gain $\log P/\log\rad(abc)$. For the Mordell equation $y^2=x^3+k$ with $P=xy|k|$, Laniewski and Müller showed that weak Hall's conjecture is equivalent to the asymptotic bound $1$ for the approximation gain \cite{LM26a}.

Integral points of $\P^1_{\w}$ carry two natural products: the \emph{Hall product} $|x_0x_1F|$ and the \emph{stacky product} $|x_0x_1|\rad(F)$, where $F=r_1x_0^{q_1}-r_0x_1^{q_0}$. The second one is the product that enters the weighted $abc$ conjecture $\wabc(q_1,q_0;r_1,-r_0)$ of \cite{Sal26}. In this paper we relate the two pairs of gains to the arithmetic of $\P^1_{\w}$.

\subsection*{Hall exponents and approximation gains} For coprime weights $q_0,q_1\ge2$ put
\[
\kappa_-=\frac{L}{L+q_0+q_1},\qquad\kappa_*=\frac{\qmax}{\qmax+1},\qquad\kappa_+=\frac{L}{q_0+q_1},\qquad\gamma(\kappa)=\frac{L}{\kappa}-(q_0+q_1),
\]
where $\qmax=\max\{q_0,q_1\}$. Then $\kappa_-<\kappa_*<1<\kappa_+$, and $\gamma(1)=L-q_0-q_1$ is the exponent in \eqref{eq:hall}. Let $\GH$ denote the approximation gain of the Hall product (Definition~\ref{def:gains}).

\begin{thmA}
Let $S$ be a set of integral pairs for the target $[r_0:r_1]$.
\begin{enumerate}[(a)]
\item If $\kappa_-\le\kappa<\kappa_+$ and $\limsup_S\GH\le\kappa$, then for every $\delta\in(0,\gamma(\kappa))$ only finitely many $\x\in S$ satisfy $|F(\x)|<|\x|_{\w}^{\gamma(\kappa)-\delta}$.
\item If $\kappa_*\le\kappa<\kappa_+$, the converse holds.
\item The constants $\kappa_-$ and $\kappa_*$ are optimal.
\end{enumerate}
In particular, \eqref{eq:hall} holds if and only if $\limsup\GH\le1$ over all integral pairs.
\end{thmA}

For $\w=(2,3)$ and $r_0=r_1=1$ the three constants are $6/11$, $3/4$ and $6/5$, and on primitive solutions of $y^2=x^3+k$ Theorem~A gives Theorem~3.1, Proposition~3.2 and Remark~3.3 of \cite{LM26a}, which are stated there for all solutions with $x,y\ge1$. The general form explains these constants: $\kappa_+$ is the gain of a point whose third term is bounded, $\kappa_-$ the gain of a point whose three terms have comparable size, and $\kappa_*$ the gain of a point with one coordinate equal to $\pm1$.

The case $\kappa=1$ of Theorem~A extends to algebraic targets $\beta$, with the Hall product replaced by $|x_0x_1G(x_0^{q_1},x_1^{q_0})|$ for the minimal form $G$ of $\beta$ (Proposition~\ref{prop:algebraic}).

\subsection*{Limit sets of gains}
Let $\Lambda(\w,\rr)$ denote the set of limits of $\GH(\x_n)$ along sequences of distinct integral pairs $\x_n$ for the target $\rr=(r_0,r_1)$.

\begin{thmB}
Let $q_0,q_1\ge2$ and $r_0,r_1>0$. Then $[\kappa_-,\kappa_*]\subseteq\Lambda(\w,\rr)\subseteq[\kappa_-,\kappa_+]$, and under the $abc$ conjecture $\Lambda(\w,\rr)\subseteq[\kappa_-,1]$. If $\rr=(1,1)$ and $q_0<q_1$, then $[\kappa_-,\rho_{\w}]\subseteq\Lambda(\w,\rr)$, where
\[
\rho_{\w}=\frac{L}{L+\nu_{\w}},\qquad\nu_{\w}=\min\Bigl\{q_1-q_0s,\;q_0-\frac{q_1}{s+1}\Bigr\},\qquad s=\lfloor q_1/q_0\rfloor.
\]
For $\w=(2,3)$ and $\rr=(1,1)$ one has $[6/11,1]\subseteq\Lambda(\w,\rr)$, and under the $abc$ conjecture $\Lambda(\w,\rr)=[6/11,1]$.
\end{thmB}

Since $\Lambda(\w,(1,1))$ does not change when the two weights and the two coordinates are exchanged, the condition $q_0<q_1$ is only a normalization. One has $0<\nu_{\w}<q_0$, hence $\kappa_*<\rho_{\w}<1$. For $q_0=2$ the minimum is the second term, and $\rho_{\w}=q_1(q_1+1)/(q_1^2+q_1+1)$, which equals $30/31$ for $\w=(2,5)$. The number $\nu_{\w}$ is the upper bound for the quantity $\gamma(q_0,q_1)$ of Beukers and Stewart given in \cite[Theorem 1.3]{BS10}, which is equivalent to Theorem 4 of Danilov \cite{Dan89} (see \cite{BS10a}): in their normalization a balanced family of pairs with $|x_0^{q_1}-x_1^{q_0}|=M^{1-1/q_0-1/q_1+\nu/L+o(1)}$ has approximation gains tending to $L/(L+\nu)$. The bound comes from two families of polynomial identities, for instance
\[
(t^6+4t)^5-(t^{15}+10t^{10}+30t^5+20)^2=-4(5t^{10}+44t^5+100),
\]
which for odd $t$ prime to $5$ gives coprime pairs with $|x_0^5-x_1^2|\asymp x_0^{5/3}$. What Theorem~B adds is the passage from one exponent to an interval of limits: we give these identities an extra parameter and show that they produce coprime pairs (Proposition~\ref{prop:lacunary}).

For $\w=(2,3)$ one has $\rho_{\w}=12/13$, and the rest of the interval $[6/11,1]$ is reached through a homogeneous form of Danilov's identity:
\begin{equation}\label{eq:homdanilov}
(124u^2+114uv+v^2)^3-(u^2+v^2)(2501u^2+261uv-v^2)^2=27u(2v-11u)^5.
\end{equation}
On a Pythagorean triple $u^2+v^2=s^2$ with $\gcd(u,v)=1$, $v$ even and $5\nmid2v-11u$, it gives an integral pair $\x=(124u^2+114uv+v^2,\,s(2501u^2+261uv-v^2))$ with $x_0^3-x_1^2=27u(2v-11u)^5$, and Danilov's family is the case $2v-11u=1$. Letting $v/u$ approach $11/2$ along Pythagorean triples at a prescribed rate gives the following.

\begin{thmBp}
For every real $c$ with $1/2\le c<3$ there are infinitely many coprime pairs of positive integers $(x_0,x_1)$ with $x_0^c\ll|x_0^3-x_1^2|\ll x_0^c$, the implied constants depending on $c$.
\end{thmBp}

The case $c=1/2$ is Danilov's theorem, and for $c\ge3/4$ simpler families suffice (Remark~\ref{rem:simpler}). Below $3/4$ the literature provides isolated exponents. Polynomial identities $f^3-g^2=k$ over $\Q$ with $\deg f=2m$, $\deg g=3m$ and $\deg k=m+1$ are known for $m\le5$ \cite{BCHS65, Elk00} and give the exponents $(m+1)/(2m)$, the smallest being $3/5$, and Dujella's integer polynomials with $\deg x=2\delta$ and $\deg(x^3-y^2)=\delta+5$ for even $\delta$ \cite{Duj11} give the exponents $(\delta+5)/(2\delta)$, which accumulate at $1/2$. Theorem~B$'$ fills the whole interval, with coprime pairs. For other weights the gap $(\rho_{\w},1)$ remains open (Question~\ref{q:gap}).

\subsection*{Frey pairs}
The weighted Belyi map of signature $(3,2)$ in \cite{Sal26} sends a coprime triple $a+b=c$ to a coprime pair $(\xi,\eta)$ with $4e\xi^3-\eta^2=27a^2b^2c^2/e^2$ and $e\mid27$; up to the factors $16$ and $-32$, the integers $e\xi$ and $e\eta$ are the invariants $c_4$ and $c_6$ of the Frey curve. Let $N=\rad(abc)$.

\begin{thmC}
For the stacky product $\PS=|\xi\eta|\rad(4e\xi^3-\eta^2)$ and $M=\max\{|\xi|^3,\eta^2\}$,
\[
\bigl|\log M-6\log c\bigr|\le6\log6,\qquad\bigl|\log\PS-(4\log c+\log|a-b|+\log N)\bigr|\le\log2916.
\]
Consequently, if the weighted $abc$ inequality $\wabc(3,2;4e,-1)$ holds with an exponent $\kappa\in[1,6/5)$ for $e\in\{1,3,9,27\}$, then the $abc$ inequality holds with exponent $\kappa/(6-5\kappa)$. If the radical Hall inequality $\rad(4e\xi^3-\eta^2)\gg_\epsilon|(\xi,\eta)|_{(2,3)}^{\gamma-\epsilon}$ holds for these four values of $e$ with some $\gamma\in(0,1]$, then the $abc$ inequality holds with exponent $1/\gamma$.
\end{thmC}

For $\kappa=1$ and $\gamma=1$ this recovers the implications of \cite[Proposition 5.15 and Corollary 5.16]{Sal26} from four weighted inequalities in signature $(3,2)$ to the $abc$ conjecture. The term $\log|a-b|$ in Theorem~C is not negligible: for triples with $a$ close to $b$ the stacky gain of the Frey pair measures the quality of the auxiliary triple $(a-b)^2+4ab=c^2$ rather than that of $a+b=c$ (Remark~\ref{rem:auxiliary}).

\subsection*{Function fields}
Let $\mathbf k$ be an algebraically closed field of characteristic $0$, let $f,g\in\mathbf k[t]$ be coprime and not both constant, $b\in\mathbf k^*$, and $h=f^{q_1}-bg^{q_0}\neq0$. Measure the stacky product by $P=\deg f+\deg g+n_0(h)$, where $n_0$ counts distinct zeros.

\begin{thmD}
The approximation gain $G_a=\max\{q_1\deg f,q_0\deg g\}/P$ satisfies $G_a\le1-1/P$. Equality holds if and only if $f$ and $g$ are squarefree and $\varphi=f^{q_1}/(bg^{q_0})$ is unramified outside $\{0,1,\infty\}$ with $\varphi(\infty)\in\{0,1,\infty\}$; the ramification indices are then $q_1$ over $0$ and $q_0$ over $\infty$ at all finite points, and the power gain equals $1$.
\end{thmD}

The Davenport--Stothers--Zannier pairs \cite{Dav65, Sto81, Zan95} are examples, and the associated rational functions are, after a Möbius transformation, weighted Belyi maps in the sense of \cite{Sal26}; see \cite{BS10} for the corresponding degree bounds for general exponents and \cite{PZ14, APZ20} for the description of such pairs by weighted plane trees and for the pairs defined over $\Q$. Thus the extremal weighted triples over function fields show no radical compression at all. Over $\Q$, the approximation gain of the members of Danilov's family tends to $1$, and under the $abc$ conjecture so does their power gain (Example~\ref{ex:danilov}).

\subsection*{The weights \texorpdfstring{$(2,5)$}{(2,5)}}
For $\w=(2,5)$ and $\rr=(1,1)$ the inequality \eqref{eq:hall} reads $|x_0^5-x_1^2|\gg x_0^{3/2-\epsilon}$. The smallest exponent known to be attained is $5/3$, from the identity displayed after Theorem~B; this is the case $(m,n)=(2,5)$ of \cite[Theorem 1.3]{BS10} and of \cite[Theorem 4]{Dan89}. Whether $3/2$ is attained is the first open case of \cite[Conjecture 1.1]{BS10} among the pairs $(2,n)$. One-parameter families $x_0=f(t)$, $x_1=g(t)$ cannot attain it, because Davenport's bound gives $\deg(f^5-g^2)\ge\frac32\deg f+1$ whenever $f^5\ne g^2$ \cite{Dav65}, \cite[Section 6]{BS10}. For $\w=(2,3)$ Danilov avoided this obstruction by means of a Pell equation \cite{Dan82}; see \cite[Section 4.2]{PZ18} and \cite{Duj11} for interpretations through Davenport--Zannier pairs and polynomial Pell equations, and \cite{Dan89, BS10} for extensions to other pairs of exponents, which give weaker bounds. Written in the variables of a Pythagorean parametrization, Danilov's family consists of the values of two binary forms over $\Q$ at coprime integer points, and in the identity \eqref{eq:homdanilov} the factor $2v-11u$, which occurs to the fifth power, becomes an irreducible indefinite quadratic form in the parameters. The next result shows that this structure is forced for the weights $(2,5)$.

\begin{thmE}
\begin{enumerate}[(a)]
\item Let $F,G\in\Q[m,n]$ be coprime binary forms of degrees $2d$ and $5d$, $d\ge1$, with $F^5\ne G^2$, and suppose that infinitely many coprime pairs $(m,n)\in\Z^2$ satisfy $0<|F(m,n)^5-G(m,n)^2|\ll|F(m,n)|^{3/2}$. Then $d$ is even and $F^5-G^2=\Lambda^{7d/2}H$, where $\Lambda\in\Q[m,n]$ is an irreducible quadratic form of positive discriminant and $H$ is a squarefree form of degree $3d$ prime to $\Lambda$. The map $F^5/G^2\colon\P^1\to\P^1$ is unramified outside $\{0,1,\infty\}$, with ramification index $5$ at each point over $0$, $2$ at each point over $\infty$, $7d/2$ at the two zeros of $\Lambda$ and $1$ at the zeros of $H$.
\item No such forms exist for $d=2$.
\item For $k\in\{5,7,9\}$ there is no identity $f^k-wg^2=h$ with $f,w,g,h\in\Q[t]$, $\deg f=\deg w=2$, $h\ne0$, $\deg h\le k-2$ and $f^k$ coprime to $wg^2$.
\end{enumerate}
\end{thmE}

Part (c) excludes the literal analogue of Danilov's identity; for $k=5$ such identities correspond to the maps in (a) with $d=2$ that factor through a map of degree $2$. For $d=2$ there are exactly four maps over $\CC$ with the ramification of (a): three Galois conjugate maps of the shape in (c), and one map with trivial automorphism group which has no model over $\R$ in which its two points of index $7$ are real (Proposition~\ref{prop:d2} and the proof of Theorem~E(b)). Thus Theorem~E reduces the existence of a Danilov-type family for $(2,5)$ to the existence of specific Belyi maps over $\Q$ (Question~\ref{q:25}). The structure in (a) holds for all weights, and also for families that come within less than $1/d$ of the exponent $L-q_0-q_1$ in the normalization of \cite{BS10} (Theorem~\ref{thm:formfamilies}). Consequently, no family given by binary forms of degree at most $3$ gives an exponent below $5/3$ for $|x^5-y^2|$ (Corollary~\ref{cor:below53}). For $\w=(3,5)$ with $d=1$ and for $\w=(2,7)$ with $d=2$ the corresponding Belyi maps exist, but none has a model over $\Q$ of the required kind (Proposition~\ref{prop:otherweights}). Numerically, the values of $x$ with $0<|x^5-y^2|<x^{3/2}$ for some $y$ occur about as often as a random model predicts (Section~\ref{sec:danilov}).

\subsection*{Relation to earlier work}
The gains are due to Müller and Taktikos \cite{MT26}, and Laniewski and Müller studied them for the Mordell equation, that is, for $\w=(2,3)$ \cite{LM26a}, and for general $abc$ triples \cite{LM26b}; Theorem~A extends the results of \cite{LM26a} to all weights and rational targets and explains the constants $\kappa_-$, $\kappa_*$, $\kappa_+$. The polynomial identities behind $\rho_{\w}$ are due to Danilov \cite{Dan89} and to Beukers and Stewart \cite{BS10}; our contribution there is the extra parameter and the coprimality, which give an interval of limits instead of one exponent. Theorem~B$'$ and the equality $\Lambda((2,3),(1,1))=[6/11,1]$ under the $abc$ conjecture are new; previously known constructions give $c=1/2$ and isolated exponents. Theorem~C makes quantitative the passage from Frey pairs to the weighted $abc$ inequalities of \cite{Sal26}. Theorem~D is a reformulation of the equality case of the Mason--Stothers inequality, and its content is the statement about the power gain. Theorem~E concerns the structure of Danilov-type families for a pair of exponents other than $(2,3)$; we have not found results of this kind in the literature.

A companion paper \cite{SalR} treats the radical Roth inequality $|\beta-u/v|\gg_\epsilon H^{-\epsilon}/\rad(uv)$ for algebraic $\beta\ne0$ and coprime $u,v$ with $H=\max\{|u|,|v|\}$, which under the $abc$ conjecture contains the archimedean case of the integral weighted Roth inequality of \cite{Sal26} for all weights at once, together with the size of the factor $H^{-\epsilon}$.

Section~\ref{sec:gains} fixes notation. Theorems A, B and B$'$ are proved in Section~\ref{sec:hall}, Theorem C in Section~\ref{sec:frey}, Theorem D in Section~\ref{sec:ff}, and Theorem~E in Section~\ref{sec:danilov}.

\subsection*{Conventions}
A coprime triple is a triple of pairwise coprime positive integers $a,b,c$ with $a+b=c$. For $\kappa\ge1$, we say that the $abc$ inequality holds with exponent $\kappa$ if for every $\epsilon>0$ there is $K_\epsilon$ with $c\le K_\epsilon\rad(abc)^{\kappa+\epsilon}$ for all coprime triples; the $abc$ conjecture is the case $\kappa=1$ \cite{Oes88}. Following \cite{Sal26}, for integers $p,q\ge1$ and nonzero integers $A,B$, the weighted $abc$ inequality $\wabc(p,q;A,B)$ with exponent $\kappa$ asserts that for every $\epsilon>0$ there is $K_\epsilon$ with
\[
\max\{|x|^p,|y|^q\}\le K_\epsilon\bigl(|xy|\rad(Ax^p+By^q)\bigr)^{\kappa+\epsilon}
\]
for all coprime integers $x,y$ with $xy(Ax^p+By^q)\neq0$. The $abc$ conjecture implies $\wabc(p,q;A,B)$ with exponent $1$ for all $p,q,A,B$ \cite[Proposition 5.10]{Sal26}.

\section{Products and gains for integral points}\label{sec:gains}

Throughout this section $\w=(q_0,q_1)$ consists of coprime positive integers, $L=q_0q_1$ and $\qmax=\max\{q_0,q_1\}$. A \emph{target} is a pair $\rr=(r_0,r_1)$ of coprime nonzero integers; it corresponds to the point $[r_0:r_1]$ of $\P^1(\Q)$ and to the form
\[
F_{\rr}(\x)=r_1x_0^{q_1}-r_0x_1^{q_0}.
\]
An \emph{integral pair} for $\rr$ is a pair $\x=(x_0,x_1)$ of coprime integers with $x_0x_1F_{\rr}(\x)\neq0$. We write $M(\x)=|\x|_{\w}^L=\max\{|x_0|^{q_1},|x_1|^{q_0}\}$, and we put
\[
R=\max\{|r_0|,|r_1|\},\qquad\tau=\tfrac12\min\{|r_0|,|r_1|\},\qquad\sigma=\frac{\min\{|r_0|,|r_1|\}}{2R}.
\]

\begin{defi}\label{def:gains}
Let $\x$ be an integral pair for $\rr$ and $F=F_{\rr}(\x)$. The \emph{Hall product} and the \emph{stacky product} of $\x$ are
\[
\PH(\x)=|x_0x_1F|,\qquad\PS(\x)=|x_0x_1|\rad(F).
\]
For $P\in\{\PH(\x),\PS(\x)\}$ with $P>1$, the \emph{approximation gain} and the \emph{power gain} of $\x$ relative to $P$ are
\[
G_a=\frac{\log M(\x)}{\log P},\qquad G_p=\frac{\log P}{\log\rad(x_0x_1F)}.
\]
We write $\GH$ and $\GS$ for the approximation gains relative to $\PH$ and $\PS$.
\end{defi}

Both products divide $x_0^{q_1}x_1^{q_0}F$ and have the same prime factors as $x_0x_1F$, so $G_p\ge1$ in both cases, and $G_aG_p=\log M(\x)/\log\rad(x_0x_1F)$ does not depend on the product. Since $\PS\le\PH$, we have $\GH\le\GS$. When $r_0=r_1=1$, the integers $|x_0|^{q_1}$, $|x_1|^{q_0}$ and $|F|$ form, up to order, a coprime triple whose largest term lies between $M(\x)$ and $2M(\x)$, so $G_aG_p$ differs from its quality by $O(1/\log\rad(x_0x_1F))$. For $\w=(2,3)$, $\rr=(1,1)$ and $(x_0,x_1)=(x,y)$, the Hall product is the product $xy|k|$ of \cite{LM26a} for the solution $(x,y,k)$ of $y^2=x^3+k$, and $\GH$ is its approximation gain.

For a set $S$ of integral pairs and a function $Z$ on $S$ we put
\[
\limsup_SZ=\lim_{T\to\infty}\sup\{Z(\x):\x\in S,\ |\x|_{\w}\ge T\},
\]
with value $-\infty$ if $S$ is finite. Since only finitely many $\x\in\Z^2$ satisfy $|\x|_{\w}\le T$, the inequality $\limsup_SZ\le\kappa$ holds if and only if, for every $\epsilon>0$, only finitely many $\x\in S$ satisfy $Z(\x)>\kappa+\epsilon$. If $|\x|_{\w}\to\infty$ along integral pairs, then $\max\{|x_0|,|x_1|\}\to\infty$, so both products tend to infinity and only finitely many integral pairs have $\PS(\x)\le1$.

\begin{lem}\label{lem:sizes}
Let $\x$ be an integral pair for $\rr$, $F=F_{\rr}(\x)$ and $M=M(\x)$.
\begin{enumerate}[(a)]
\item $|x_0|\le M^{1/q_1}$, $|x_1|\le M^{1/q_0}$, hence $|x_0x_1|\le M^{(q_0+q_1)/L}=|\x|_{\w}^{q_0+q_1}$, and $|F|\le2RM$.
\item If $|F|<\tau M$, then $\min\{|x_0|^{q_1},|x_1|^{q_0}\}\ge\sigma M$, hence $|x_0x_1|\ge(\sigma M)^{(q_0+q_1)/L}$.
\item If $|F|\ge\tau M$, then $\PH(\x)\ge\tau M^{1+1/\qmax}$.
\end{enumerate}
\end{lem}

\begin{proof}
(a) is immediate from the definitions. For (b), suppose first $M=|x_0|^{q_1}$. Then
\[
|r_0||x_1|^{q_0}\ge|r_1|M-|F|>(|r_1|-\tau)M\ge\tfrac12|r_1|M,
\]
so $|x_1|^{q_0}\ge(|r_1|/2|r_0|)M\ge\sigma M$, and $|x_0|^{q_1}=M\ge\sigma M$ since $\sigma\le1/2$. The case $M=|x_1|^{q_0}$ is symmetric. Taking roots gives $|x_0|\ge(\sigma M)^{1/q_1}$ and $|x_1|\ge(\sigma M)^{1/q_0}$. For (c), the coordinate $x_i$ with $|x_i|^{L/q_i}=M$ satisfies $|x_i|=M^{q_i/L}\ge M^{1/\qmax}$, and the other coordinate is a nonzero integer. Hence $\PH(\x)\ge M^{1/\qmax}|F|\ge\tau M^{1+1/\qmax}$.
\end{proof}

\begin{rem}\label{rem:orbifold}
Products of this kind have a simple geometric reading. Let $A,B,C$ be nonzero integers, $p,q,r\ge1$, and let $x,y,z$ be nonzero integers with $Ax^p+By^q=Cz^r$. If $c$ denotes the largest of $|Ax^p|$, $|By^q|$, $|Cz^r|$, then $|xyz|\le c^{1/p+1/q+1/r}$, so
\[
\frac{\log c}{\log|xyz|}\ge\Bigl(\frac1p+\frac1q+\frac1r\Bigr)^{-1},
\]
with near equality when the three terms have comparable size. The right-hand side exceeds $1$ exactly when the orbifold $\P^1$ with multiplicities $p,q,r$ at three points is hyperbolic, and this is the classical reason why the $abc$ conjecture gives finiteness for primitive solutions of hyperbolic generalized Fermat equations \cite{DG95}. The Hall product of an integral pair corresponds to the multiplicities $q_1$, $q_0$ and $1$. When the three terms are comparable the bound is $(1/q_0+1/q_1+1)^{-1}=\kappa_-$, and when $F$ is bounded the ratio becomes $(1/q_0+1/q_1)^{-1}=\kappa_+$; these are the two ends of the range in Theorem~A.
\end{rem}

\section{Hall exponents and approximation gains}\label{sec:hall}

In this section $q_0,q_1\ge2$, so that $\kappa_-<\kappa_*<1<\kappa_+$ with the notation of the introduction. Indeed $\kappa_*<1$ is clear, $\kappa_+>1$ is equivalent to $(q_0-1)(q_1-1)>1$, and $\kappa_-<\kappa_*$ is equivalent to $L<\qmax(q_0+q_1)$, which holds since $L=\qmax\min\{q_0,q_1\}$. For $\kappa\in[\kappa_-,\kappa_+)$ the exponent $\gamma(\kappa)=L/\kappa-(q_0+q_1)$ lies in $(0,L]$, and $\gamma$ is decreasing.

\begin{thm}\label{thm:hall}
Let $\rr$ be a target and $S$ a set of integral pairs for $\rr$.
\begin{enumerate}[(a)]
\item Let $\kappa_-\le\kappa<\kappa_+$. If $\limsup_S\GH\le\kappa$, then for every $\delta\in(0,\gamma(\kappa))$ only finitely many $\x\in S$ satisfy $|F_{\rr}(\x)|<|\x|_{\w}^{\gamma(\kappa)-\delta}$.
\item Let $\kappa_*\le\kappa<\kappa_+$. If for every $\delta\in(0,\gamma(\kappa))$ only finitely many $\x\in S$ satisfy $|F_{\rr}(\x)|<|\x|_{\w}^{\gamma(\kappa)-\delta}$, then $\limsup_S\GH\le\kappa$.
\item If $S$ is infinite, then $\limsup_S\GH\ge\kappa_-$, and there is an infinite $S$ with $\GH\to\kappa_-$. For every $\kappa\in[\kappa_-,\kappa_*)$ there is a set $S$ that satisfies the hypothesis of (b) but has $\limsup_S\GH=\kappa_*>\kappa$.
\end{enumerate}
\end{thm}

\begin{proof}
(a) Write $\gamma=\gamma(\kappa)$ and suppose that infinitely many $\x\in S$ satisfy $|F_{\rr}(\x)|<|\x|_{\w}^{\gamma-\delta}$. Along these $\x$ we have $|\x|_{\w}\to\infty$, and by Lemma~\ref{lem:sizes}(a)
\[
\PH(\x)\le|\x|_{\w}^{q_0+q_1+\gamma-\delta},\qquad M(\x)=|\x|_{\w}^L.
\]
Hence $\GH(\x)\ge L/(q_0+q_1+\gamma-\delta)$ for all but finitely many of them. Since $L/(q_0+q_1+\gamma)=\kappa$, the right-hand side equals $\kappa+\eta$ for some $\eta>0$, and $\limsup_S\GH\ge\kappa+\eta$.

(b) Suppose that $\epsilon>0$ and that infinitely many $\x\in S$ satisfy $\GH(\x)>\kappa+\epsilon$. Decreasing $\epsilon$, we may assume $\kappa+\epsilon<\kappa_+$, so that $\gamma(\kappa+\epsilon)>0$. For the pairs with $|F_{\rr}(\x)|\ge\tau M(\x)$, Lemma~\ref{lem:sizes}(c) gives
\[
\GH(\x)\le\frac{\log M(\x)}{(1+1/\qmax)\log M(\x)+\log\tau},
\]
which tends to $\kappa_*<\kappa+\epsilon$ as $M(\x)\to\infty$. Hence only finitely many of them satisfy $\GH(\x)>\kappa+\epsilon$, and infinitely many $\x\in S$ satisfy both $\GH(\x)>\kappa+\epsilon$ and $|F_{\rr}(\x)|<\tau M(\x)$. For these, $\PH(\x)<M(\x)^{1/(\kappa+\epsilon)}$, and Lemma~\ref{lem:sizes}(b) gives $\PH(\x)\ge(\sigma M(\x))^{(q_0+q_1)/L}|F_{\rr}(\x)|$. Therefore
\[
|F_{\rr}(\x)|<\sigma^{-(q_0+q_1)/L}M(\x)^{1/(\kappa+\epsilon)-(q_0+q_1)/L}=\sigma^{-(q_0+q_1)/L}|\x|_{\w}^{\gamma(\kappa+\epsilon)}.
\]
Put $\delta=\frac12(\gamma(\kappa)-\gamma(\kappa+\epsilon))$, so that $0<\delta<\frac12\gamma(\kappa)$. For $|\x|_{\w}$ large the last bound gives $|F_{\rr}(\x)|<|\x|_{\w}^{\gamma(\kappa)-\delta}$, and this happens for infinitely many $\x\in S$, contrary to the hypothesis.

(c) By Lemma~\ref{lem:sizes}(a), $\PH(\x)\le2RM(\x)^{1+(q_0+q_1)/L}$, so
\[
\GH(\x)\ge\frac{\log M(\x)}{\log2R+\kappa_-^{-1}\log M(\x)},
\]
and the first assertion follows. For the second, choose $\ell\in\{2,3\}$ with $r_1\ne\ell^{q_0}r_0$ and let $S$ consist of the pairs $(n^{q_0},\ell n^{q_1}+1)$ with $n\ge2$ and $F_{\rr}(n^{q_0},\ell n^{q_1}+1)\ne0$. They are coprime, $M\asymp n^L$, $|x_0x_1|\asymp n^{q_0+q_1}$, and $F=(r_1-\ell^{q_0}r_0)n^L+O(n^{L-q_1})$, so $|F|\asymp n^L$ and $\GH\to L/(L+q_0+q_1)=\kappa_-$. For the last assertion suppose $q_1=\qmax$; the other case is symmetric. Let $S$ consist of the pairs $(n,1)$ with $n\ge2$ and $F_{\rr}(n,1)\ne0$. Then $M=n^{q_1}$, $|\x|_{\w}=n^{1/q_0}$ and $|F|=|r_1n^{q_1}-r_0|\asymp|\x|_{\w}^L$. Since $\gamma(\kappa)\le L$, only finitely many members satisfy $|F|<|\x|_{\w}^{\gamma(\kappa)-\delta}$, so the hypothesis of (b) holds. On the other hand $\PH=n|F|\asymp n^{q_1+1}$, so $\GH\to q_1/(q_1+1)=\kappa_*$.
\end{proof}

\begin{cor}\label{cor:hallequiv}
For a target $\rr$, the inequality \eqref{eq:hall} holds for all integral pairs if and only if $\limsup\GH\le1$ over all integral pairs for $\rr$.
\end{cor}

\begin{proof}
Since $\kappa_*<1<\kappa_+$ and $\gamma(1)=L-q_0-q_1$, this is the case $\kappa=1$ of Theorem~\ref{thm:hall}, together with the fact that finitely many exceptions in \eqref{eq:hall} can be absorbed into the implied constant.
\end{proof}

\begin{rem}\label{rem:LM}
For $\w=(2,3)$ and $\rr=(1,1)$ one has $\kappa_-=6/11$, $\kappa_*=3/4$, $\kappa_+=6/5$ and $\gamma(\kappa)=6/\kappa-5$. For a solution of $y^2=x^3+k$ with $|k|<x^3/2$ one has $|\x|_{\w}\asymp x^{1/2}$, so $|\x|_{\w}^{\gamma(\kappa)}$ corresponds to $x^{3/\kappa-5/2}$. On primitive solutions, Theorem~\ref{thm:hall} therefore gives Theorem~3.1, Proposition~3.2 and Remark~3.3 of \cite{LM26a}, and the family $(n,1)$ in part (c) is the family $(n,1,1-n^3)$ used there.
\end{rem}

\begin{rem}\label{rem:distance}
Let $\x$ be an integral pair, $P=[x_0:x_1]_{\w}$, and let $\alpha\in\P^1_{\w}(\bQ)$ satisfy $\Phi(\alpha)=[r_0:r_1]$. The weighted chordal distance of \cite[Definition 3.4]{Sal26} is $\delta_\infty(P,\alpha)=|F_{\rr}(\x)|/(R\,M(\x))$, so that
\[
-\log\delta_\infty(P,\alpha)=\Bigl(1-\frac1{\GH(\x)}\Bigr)L\log|\x|_{\w}+\log|x_0x_1|+\log R.
\]
On balanced pairs, where $\log|x_0x_1|=(q_0+q_1)\log|\x|_{\w}+O(1)$, the bound $\GH\le1+o(1)$ is therefore the same as $-\log\delta_\infty(P,\alpha)\le(q_0+q_1+o(1))\log|\x|_{\w}$, the integral exponent of \cite{Sal26}.
\end{rem}

The stacky product behaves in the same way on the part of the plane where the two powers are balanced, and it is exactly the product of the weighted $abc$ conjecture.

\begin{prop}\label{prop:stacky}
Let $\rr$ be a target and $S$ a set of integral pairs for $\rr$.
\begin{enumerate}[(a)]
\item Let $\kappa_-\le\kappa<\kappa_+$. If $\limsup_S\GS\le\kappa$, then for every $\delta\in(0,\gamma(\kappa))$ only finitely many $\x\in S$ satisfy $\rad F_{\rr}(\x)<|\x|_{\w}^{\gamma(\kappa)-\delta}$.
\item If moreover $|F_{\rr}(\x)|<\tau M(\x)$ for all $\x\in S$, then the converse of (a) holds for every $\kappa\in[\kappa_-,\kappa_+)$.
\item The inequality $\wabc(q_1,q_0;r_1,-r_0)$ holds with exponent $\kappa$ if and only if $\limsup\GS\le\kappa$ over all integral pairs for $\rr$.
\end{enumerate}
\end{prop}

\begin{proof}
For (a) and (b), repeat the proof of Theorem~\ref{thm:hall}(a) and of the second half of Theorem~\ref{thm:hall}(b) with $\rad F_{\rr}(\x)$ in place of $|F_{\rr}(\x)|$; the case $|F_{\rr}(\x)|\ge\tau M(\x)$ does not occur in (b). For (c), the inequality $\wabc(q_1,q_0;r_1,-r_0)$ with exponent $\kappa$ states that $M(\x)\le K_\epsilon\PS(\x)^{\kappa+\epsilon}$ for all integral pairs, that is, $\GS(\x)\le\kappa+\epsilon+\log K_\epsilon/\log\PS(\x)$, and $\PS(\x)\to\infty$ as $|\x|_{\w}\to\infty$.
\end{proof}

Outside the balanced region the hypothesis of Proposition~\ref{prop:stacky}(a) gives little control of $\GS$. For $\x=(n,1)$ with $q_1=\qmax$ one has $|\x|_{\w}=n^{1/q_0}$, so for $\kappa=1$ that hypothesis asks only for $\rad F\ge n^{q_1-1-q_1/q_0-\delta}$, whereas $\GS(\x)\le1+o(1)$ asks for $\rad F\ge n^{q_1-1-o(1)}$. The second is an $abc$-type statement about the triple $(r_1n^{q_1},r_0,F)$ rather than a Hall-type one.

The criterion of Corollary~\ref{cor:hallequiv} extends to algebraic targets. Since the conjugates of the target enter through its minimal form, the condition must be imposed at every real conjugate.

\begin{prop}\label{prop:algebraic}
Let $\beta\in\bQ$ be nonzero and let $G\in\Z[U,V]$ be a primitive irreducible form of degree $d$ with $G(\beta,1)=0$. For coprime $\x=(x_0,x_1)$ with $x_0x_1G(x_0^{q_1},x_1^{q_0})\ne0$ and $|x_0x_1G(x_0^{q_1},x_1^{q_0})|>1$ put
\[
G_\beta(\x)=\frac{d\log M(\x)}{\log|x_0x_1G(x_0^{q_1},x_1^{q_0})|}.
\]
Then $\limsup G_\beta\le1$ over these pairs if and only if, for every real conjugate $\beta'$ of $\beta$ and every $\epsilon>0$,
\begin{equation}\label{eq:hallalg}
|x_0^{q_1}-\beta'x_1^{q_0}|\gg_{\epsilon}|\x|_{\w}^{L-q_0-q_1-\epsilon}
\end{equation}
for all coprime $\x$ with $x_0x_1\ne0$ and $x_0^{q_1}\ne\beta'x_1^{q_0}$. For $d=1$ this is Corollary~\ref{cor:hallequiv}.
\end{prop}

\begin{proof}
Write $u=x_0^{q_1}$, $v=x_1^{q_0}$, $H=M(\x)=\max\{|u|,|v|\}$ and $G=g_0\prod_{i=1}^d(U-\beta_iV)$, where $\beta_1,\dots,\beta_d$ are the conjugates of $\beta$; here $g_0\ne0$ and $\beta_i\ne0$. Choose $\eta>0$ smaller than half the distance between any two distinct real conjugates and smaller than $\frac12\min_i|\beta_i|$.

If $|u/v-\beta_i|\ge\eta$ for every real conjugate $\beta_i$, then $[u:v]$ lies in a compact subset of $\P^1(\R)$ on which $G$ does not vanish, so $|G(u,v)|\ge cH^d$ with $c>0$ depending only on $G$ and $\eta$, and $G_\beta(\x)\le d\log H/(d\log H+\log c)$, which tends to $1$. Otherwise $|u/v-\beta_i|<\eta$ for exactly one real conjugate $\beta_i$. Then $|u|\asymp|v|\asymp H$, hence $|x_0x_1|\asymp|\x|_{\w}^{q_0+q_1}$, and $|u/v-\beta_j|\asymp1$ for $j\ne i$, so $|G(u,v)|\asymp H^{d-1}|u-\beta_iv|$. Consequently
\[
G_\beta(\x)=\frac{dL\log|\x|_{\w}}{\bigl((d-1)L+q_0+q_1\bigr)\log|\x|_{\w}+\log|u-\beta_iv|+O(1)}.
\]
If \eqref{eq:hallalg} holds at every real conjugate, the denominator is at least $(dL-\epsilon)\log|\x|_{\w}+O_\epsilon(1)$ in this case, and $\limsup G_\beta\le1$. Conversely, if \eqref{eq:hallalg} fails at some real conjugate $\beta_i$ for some $\epsilon$, there are infinitely many $\x$ with $|u-\beta_iv|<|\x|_{\w}^{L-q_0-q_1-\epsilon}$. For these $|u-\beta_iv|=o(H)$, so $|v|\asymp H$ and $u/v\to\beta_i$; they lie in the second case and satisfy $G_\beta(\x)\ge dL/(dL-\epsilon)+o(1)$.
\end{proof}

\subsection{Families of identities}
To produce pairs with small $|F|$ we use polynomial identities in which $F$ is divisible by a high power of a variable or of a quadratic form, and we then let this factor grow at a prescribed rate. The first family works for all weights. It consists of the identities used by Danilov \cite{Dan89} and by Beukers and Stewart \cite[Lemmas 3.2 and 3.3]{BS10} for the problem of neighboring powers, with an additional parameter $c$; parts (b) and (c), which allow us to produce coprime pairs, are not needed in \cite{BS10}.

\begin{prop}\label{prop:lacunary}
Let $2\le q_0<q_1$ be coprime and $s=\lfloor q_1/q_0\rfloor$. Let $(a,\omega)$ be one of the pairs $(1,q_0)$ and $(s+1,q_1)$, and put $k=\lfloor q_1a/\omega\rfloor$, so that $k=s$ in the first case and $k=s+1$ in the second. Put
\[
f(t,c)=t^{q_0a-\omega}(t^{\omega}+c),\qquad g(t,c)=\sum_{j=0}^{k}\binom{q_1/q_0}{j}c^jt^{q_1a-j\omega}.
\]
\begin{enumerate}[(a)]
\item $f^{q_1}-g^{q_0}=c^{k+1}h$ with $h\in\Q[t,c]$, and $h(t,0)=h_0t^e$ with $e=q_0q_1a-(k+1)\omega$ and $h_0=q_0\binom{q_1/q_0}{k+1}\ne0$. Moreover $f$, $g$ and $h$ are weighted homogeneous of degrees $q_0a$, $q_1a$ and $e$ for the weights $1$ of $t$ and $\omega$ of $c$.
\item $g(t,q_0^2c')\in\Z[t,c']$.
\item There is a nonzero integer $\Delta$, depending on $\w$ and $(a,\omega)$, such that $f(t,q_0^2c')$ and $g(t,q_0^2c')$ are coprime for all integers $t,c'$ with $\rad(\Delta)\mid c'$ and $\gcd(t,c')=1$.
\end{enumerate}
\end{prop}

\begin{proof}
(a) Note that $q_0a-\omega\ge0$, with equality only in the first case. Weighted homogeneity of $f$ and $g$ is clear, and $f=t^{q_0a}(1+ct^{-\omega})$. In the ring $\Q(t)[[c]]$ put $\mathcal Y=t^{q_1a}(1+ct^{-\omega})^{q_1/q_0}=\sum_{j\ge0}\binom{q_1/q_0}{j}c^jt^{q_1a-j\omega}$. Then $\mathcal Y^{q_0}=f^{q_1}$, and since $k$ is the largest $j$ with $q_1a-j\omega\ge0$, we have $\mathcal Y=g+c^{k+1}Z$ with $Z\equiv\binom{q_1/q_0}{k+1}t^{q_1a-(k+1)\omega}\pmod c$. Hence
\[
f^{q_1}-g^{q_0}=(\mathcal Y-g)\sum_{i=0}^{q_0-1}\mathcal Y^ig^{q_0-1-i}=c^{k+1}Z\sum_{i=0}^{q_0-1}\mathcal Y^ig^{q_0-1-i},
\]
and the last sum is congruent to $q_0t^{q_1a(q_0-1)}$ modulo $c$. Since $f^{q_1}-g^{q_0}$ is a polynomial in $c$ over $\Q[t]$ that is divisible by $c^{k+1}$ in $\Q(t)[[c]]$, it is divisible by $c^{k+1}$ in $\Q[t,c]$, and $h(t,0)=q_0\binom{q_1/q_0}{k+1}t^{q_0q_1a-(k+1)\omega}$. The binomial coefficient is nonzero because $q_1/q_0\notin\Z$, and $h$ is weighted homogeneous of degree $q_0q_1a-(k+1)\omega=e$.

(b) Write $a'/b'=q_1/q_0$ in lowest terms, so that $\binom{a'/b'}{j}=\prod_{i<j}(a'-ib')/(b'^jj!)$. For a prime $p\nmid b'$, the numerator is a product of $j$ consecutive terms of an arithmetic progression with difference prime to $p$, so it is divisible by $p^{v_p(j!)}$. For a prime $p\mid b'$ one has $v_p(j!)<j\le jv_p(b')$, so $v_p(b'^jj!)<v_p(b'^{2j})$. Hence $b'^{2j}\binom{a'/b'}{j}\in\Z$, and $q_0^{2j}c'^j\binom{q_1/q_0}{j}$ is an integer multiple of $c'^j$.

(c) The polynomials $\tilde f=f(t,q_0^2c')$ and $\tilde g=g(t,q_0^2c')$ lie in $\Z[t,c']$, are monic in $t$ of degrees $q_0a$ and $q_1a$, and are weighted homogeneous for the weights $1$ of $t$ and $\omega$ of $c'$. Their resultant $\mathcal R(c')=\operatorname{Res}_t(\tilde f,\tilde g)$ satisfies $\mathcal R(\mu^{\omega}c')=\mu^{q_0q_1a^2}\mathcal R(c')$, so $\mathcal R(c')=\Delta c'^{q_0q_1a^2/\omega}$ with $\Delta=\mathcal R(1)\in\Z$, and $A\tilde f+B\tilde g=\mathcal R$ for some $A,B\in\Z[t,c']$. We have $\Delta\ne0$. Indeed, at a zero $t$ of $t^{\omega}+q_0^2$ we have $q_0^2t^{-\omega}=-1$ and
\[
\tilde g(t,1)=t^{q_1a}\sum_{j=0}^{k}(-1)^j\binom{q_1/q_0}{j}=(-1)^kt^{q_1a}\binom{q_1/q_0-1}{k}\ne0,
\]
and in the second case $t=0$ is also a zero of $\tilde f(t,1)$, where $\tilde g(0,1)=q_0^{2k}\binom{q_1/q_0}{k}\ne0$. Now let $p$ be a prime dividing $\tilde f(t,c')$ and $\tilde g(t,c')$. Then $p$ divides $\Delta c'^{q_0q_1a^2/\omega}$. If $p\mid c'$, then $\tilde f(t,c')\equiv t^{q_0a}\pmod p$, so $p\mid t$, contrary to $\gcd(t,c')=1$. Hence $p\mid\Delta$, and then $p\mid c'$ because $\rad(\Delta)\mid c'$, a contradiction.
\end{proof}

For $\w=(2,5)$ one has $s=2$. The second case with $c=4c'$ gives $\Delta=-2^{12}\cdot5$ and the identity
\[
(t^6+4c't)^5-(t^{15}+10c't^{10}+30c'^2t^5+20c'^3)^2=-4c'^4(5t^{10}+44c't^5+100c'^2).
\]
For $c'=1$ the two bases are coprime whenever $t$ is odd and prime to $5$: the only possible common primes are $2$ and $5$, the first base is odd, and modulo $5$ the second base is $t^{15}$.

The second family is special to the weights $(2,3)$. It is Danilov's identity written homogeneously and in the coordinates in which its quadratic factor becomes a sum of two squares.

\begin{prop}\label{prop:homdanilov}
The identity \eqref{eq:homdanilov} holds in $\Z[u,v]$. Let $u,v,s$ be integers with $u^2+v^2=s^2$, $\gcd(u,v)=1$, $v$ even and $s>0$, and put
\[
x_0=124u^2+114uv+v^2,\qquad x_1=s(2501u^2+261uv-v^2),\qquad\lambda=2v-11u.
\]
Then $x_0^3-x_1^2=27u\lambda^5$, and $x_0$ and $x_1$ are coprime if and only if $5\nmid\lambda$.
\end{prop}

\begin{proof}
The identity is checked by expanding both sides. It is the homogeneous form $X_0^3-W_0Y_0^2=27\lambda^5(2t-\lambda)$ of the identity in Example~\ref{ex:danilov}, with $X_0=5^5t^2-3000t\lambda+719\lambda^2$, $Y_0=5^6t^2-5^3\cdot123\,t\lambda+3781\lambda^2$ and $W_0=125t^2-114t\lambda+26\lambda^2$, after the substitution $t=v-5u$, $\lambda=2v-11u$: then $2t-\lambda=u$, $W_0=u^2+v^2$, and $X_0$, $Y_0$ become the forms $X$, $Y$ below. Write $X(u,v)=124u^2+114uv+v^2$ and $Y(u,v)=2501u^2+261uv-v^2$. Since $v$ is even, $u$ and $s$ are odd, and $Y(u,v)\equiv u^2\pmod2$, so $x_1$ is odd. The resultants of the binary forms $X$ and $Y$ and of $X$ and $u^2+v^2$ are $-3^2\cdot5^{10}$ and $3^2\cdot5^5$. As $\gcd(u,v)=1$, a prime dividing $X(u,v)$ and $Y(u,v)$ divides the first resultant, and a prime dividing $X(u,v)$ and $s$ divides $X(u,v)$ and $u^2+v^2=s^2$, hence the second resultant. So a common prime factor of $x_0$ and $x_1$ is $3$ or $5$. Modulo $3$ we have $X\equiv u^2+v^2\not\equiv0$, because $-1$ is not a square modulo $3$. Modulo $5$ we have $X\equiv(2u+v)^2$ and $\lambda\equiv2(v+2u)$, so $5\mid x_0$ if and only if $5\mid\lambda$. Finally, if $v\equiv3u\pmod5$, then $Y(u,v)\equiv u^2+uv-v^2\equiv-5u^2\equiv0\pmod5$, so $5\mid x_1$ as well.
\end{proof}

The primitive solutions of $u^2+v^2=s^2$ with $v$ even are $u=m^2-n^2$, $v=2mn$, $s=m^2+n^2$ with $\gcd(m,n)=1$ and $m\not\equiv n\pmod2$. In these coordinates $\lambda=-11m^2+4mn+11n^2$, which is an irreducible indefinite form with zeros $m/n=(2\pm5\sqrt5)/11$, and $\lambda\equiv-(m+3n)^2\pmod5$. The value $\lambda$ is small exactly when $m/n$ is close to one of these zeros. We control the distance by means of continued fractions.

\begin{lem}\label{lem:cf}
Let $\alpha$ be a real irrational number with partial quotients $a_1,a_2,\dots$ bounded by $A$, let $p_k/q_k$ be its convergents, and let $k\ge1$ and $U\ge2(A+2)$ be integers. Then $(m,n)=U(p_k,q_k)+(p_{k-1},q_{k-1})$ is a coprime pair with $Uq_k\le n\le(U+1)q_k$ and
\[
\frac{U}{2(A+2)q_k}\le|m-\alpha n|\le\frac{2U}{q_k}.
\]
\end{lem}

\begin{proof}
The pair is coprime because $p_kq_{k-1}-p_{k-1}q_k=\pm1$. Put $\delta_j=p_j-\alpha q_j$. The numbers $\delta_k$ and $\delta_{k-1}$ have opposite signs, $|\delta_{k-1}|<1/q_k$, and $|\delta_k|>1/(q_k+q_{k+1})\ge1/((A+2)q_k)$ because $q_{k+1}=a_{k+1}q_k+q_{k-1}\le(A+1)q_k$. Since $m-\alpha n=U\delta_k+\delta_{k-1}$, we get $|m-\alpha n|\ge(U-A-2)/((A+2)q_k)\ge U/(2(A+2)q_k)$ and $|m-\alpha n|\le(U+1)/q_k\le2U/q_k$.
\end{proof}

\begin{thm}\label{thm:intermediate}
For every real $c$ with $1/2\le c<3$ there are infinitely many coprime pairs of positive integers $(x_0,x_1)$ with $x_0^c\ll|x_0^3-x_1^2|\ll x_0^c$, the implied constants depending on $c$. They can be taken of the form of Proposition~\ref{prop:homdanilov}, with $x_0\asymp u^2$ and $|2v-11u|\asymp|u|^{(2c-1)/5}$.
\end{thm}

\begin{proof}
Let $\alpha=(2+5\sqrt5)/11$ and $\alpha'=(2-5\sqrt5)/11$, so that $\lambda(m,n)=-11(m-\alpha n)(m-\alpha'n)$. The continued fraction of $\alpha$ is $[1;\overline{5,22,5,1,1}]$, so its partial quotients are bounded by $A=22$. Put $\theta=(2c-1)/5\in[0,1)$. For $k\ge1$ consider $(m,n)=U(p_k,q_k)+(p_{k-1},q_{k-1})$ with $U$ to be chosen. Then $(m,n)^T=M_k(U,1)^T$ with $M_k=\bigl(\begin{smallmatrix}p_k&p_{k-1}\\q_k&q_{k-1}\end{smallmatrix}\bigr)\in\mathrm{GL}_2(\Z)$, so $M_k$ is invertible modulo $10$. As $U$ runs modulo $2$, the vector $(m,n)$ takes two distinct nonzero values in $(\Z/2)^2$, so one of them is $(1,0)$ or $(0,1)$. As $U$ runs modulo $5$, the vector $(m,n)$ runs through an affine line in $(\Z/5)^2$ that avoids the origin, so it meets the line $m\equiv2n$ at most once. Hence there is a residue class $U\equiv U_k\pmod{10}$ for which $m\not\equiv n\pmod2$ and $m\not\equiv2n\pmod5$, that is, $5\nmid\lambda(m,n)$. If $\theta=0$ let $U$ be the least integer $\ge2(A+2)$ in this class; if $\theta>0$ let $U$ be the least integer $\ge\max\{2(A+2),q_k^{\theta/(1-\theta)}\}$ in this class.

By Lemma~\ref{lem:cf}, $(m,n)$ is coprime, $n\asymp Uq_k$ and $|m-\alpha n|\asymp U/q_k$. Since $|m-\alpha n|\le2U/q_k\le2n/q_k^2$, we get $|m-\alpha'n|\asymp n$ and $|\lambda(m,n)|\asymp U^2$, with constants depending only on $\alpha$. Let $u=m^2-n^2$, $v=2mn$, $s=m^2+n^2$, and let $\x=(x_0,x_1)$ be as in Proposition~\ref{prop:homdanilov}; it is coprime. As $k\to\infty$ we have $n\to\infty$ and $m/n\to\alpha$, so $v/u\to2\alpha/(\alpha^2-1)=11/2$, $|u|\asymp n^2$, and
\[
\frac{x_0}{u^2}\to124+114\cdot\frac{11}2+\frac{121}4=\frac{5^5}4,\qquad\frac{x_1}{|u|^3}\to\frac{5\sqrt5}2\cdot\Bigl(2501+261\cdot\frac{11}2-\frac{121}4\Bigr)=\frac{5^{15/2}}8.
\]
In particular $x_0,x_1>0$ for $k$ large. If $\theta=0$, then $U$ is bounded and $|x_0^3-x_1^2|=27|u||\lambda|^5\asymp n^2\asymp x_0^{1/2}$. If $\theta>0$, then $U\asymp q_k^{\theta/(1-\theta)}$, hence $n\asymp U^{1/\theta}$ and
\[
|x_0^3-x_1^2|=27|u||\lambda|^5\asymp n^2U^{10}\asymp n^{2+10\theta}=n^{4c}\asymp x_0^c.
\]
Distinct $k$ give distinct pairs since $n\to\infty$.
\end{proof}

We now describe part of the set of values that the approximation gain of the Hall product can approach.

\begin{thm}\label{thm:limits}
Let $q_0,q_1\ge2$, let $\rr=(r_0,r_1)$ with $r_0,r_1>0$, and let $\Lambda=\Lambda(\w,\rr)$ be the set of limits of $\GH(\x_n)$ along sequences of distinct integral pairs $\x_n$.
\begin{enumerate}[(a)]
\item $\Lambda\subseteq[\kappa_-,\kappa_+]$, and under the $abc$ conjecture $\Lambda\subseteq[\kappa_-,1]$.
\item $[\kappa_-,\kappa_*]\subseteq\Lambda$.
\item If $\rr=(1,1)$ and $q_0<q_1$, then $[\kappa_-,\rho_{\w}]\subseteq\Lambda$, with $\rho_{\w}$ as in Theorem~B.
\item If $\w=(2,3)$ and $\rr=(1,1)$, then $[6/11,1]\subseteq\Lambda$, and under the $abc$ conjecture $\Lambda=[6/11,1]$.
\end{enumerate}
\end{thm}

\begin{proof}
Along distinct integral pairs $|\x|_{\w}\to\infty$.

(a) Every limit is at least $\kappa_-$ by Theorem~\ref{thm:hall}(c). If $|F_{\rr}(\x)|\ge\tau M(\x)$, Lemma~\ref{lem:sizes}(c) gives $\GH(\x)\le\kappa_*+o(1)$. Otherwise Lemma~\ref{lem:sizes}(b) and $|F_{\rr}(\x)|\ge1$ give $\PH(\x)\ge(\sigma M(\x))^{(q_0+q_1)/L}$, so $\GH(\x)\le\kappa_++o(1)$. Under the $abc$ conjecture, \eqref{eq:hall} holds by \cite[Theorem 5.7(b)]{Sal26}, applied with $S=\{\infty\}$ and one preimage of $[r_0:r_1]$, since $-\log\delta_\infty(P,\alpha)=\log M(\x)-\log|F_{\rr}(\x)|+\log R$ by Remark~\ref{rem:distance} (see also \cite{SalR}). Corollary~\ref{cor:hallequiv} then gives $\Lambda\subseteq[\kappa_-,1]$.

(b) Suppose $q_0<q_1$; the case $q_1<q_0$ is the same with the roles of the coordinates exchanged. Then $\kappa_*=q_1/(q_1+1)=L/(L+q_0)$. Let $0\le\theta<1$. For a prime $p$ put $V=r_1p^{q_1}/r_0$ and $y=\lceil V^{1/q_0}\rceil+\lceil V^{\theta/q_0}\rceil$, and let $x_1=y$ if $p\nmid y$ and $x_1=y+1$ otherwise. Then $\x=(p,x_1)$ is a coprime pair, and $x_1-V^{1/q_0}$ lies between $V^{\theta/q_0}$ and $V^{\theta/q_0}+3$. By the mean value theorem, $|F_{\rr}(\x)|=r_0(x_1^{q_0}-V)\asymp V^{(q_0-1+\theta)/q_0}$ as $p\to\infty$. Since $V\asymp p^{q_1}$ and $x_1\asymp p^{q_1/q_0}$, we get $M(\x)\asymp p^{q_1}$ and $\PH(\x)=px_1|F_{\rr}(\x)|\asymp p^{1+q_1+\theta q_1/q_0}$, hence
\[
\GH(\x)\to\frac{q_1}{1+q_1+\theta q_1/q_0}=\frac{L}{L+q_0+\theta q_1}.
\]
As $\theta$ runs through $[0,1)$ the limit runs through $(\kappa_-,\kappa_*]$, and $\kappa_-\in\Lambda$ by Theorem~\ref{thm:hall}(c).

(c) For each of the two choices of $(a,\omega)$ in Proposition~\ref{prop:lacunary} put $\nu=q_0+q_1-(k+1)\omega/a$; thus $\nu=q_1-q_0s$ for $(a,\omega)=(1,q_0)$ and $\nu=q_0-q_1/(s+1)$ for $(a,\omega)=(s+1,q_1)$. Choose $(a,\omega)$ with $\nu=\nu_{\w}$, and let $f,g,h,\Delta,e,k$ be as in Proposition~\ref{prop:lacunary}. Put $B=2\rad(q_0\Delta)$ and let $0\le\theta<1$. For $t\equiv1\pmod B$ let $j\ge1$ be the least integer with $B^j\ge t^{\omega\theta}$, put $c'=B^j$, $c=q_0^2c'$ and $\x=(f(t,c),g(t,c))$. By Proposition~\ref{prop:lacunary}, $\x$ is a pair of coprime positive integers; positivity holds because the coefficients $\binom{q_1/q_0}{j}$ with $j\le k<q_1/q_0+1$ are positive. As $t\to\infty$ we have $t^{\omega\theta}\le c'<Bt^{\omega\theta}$, so $y=ct^{-\omega}\to0$ because $\theta<1$. Hence $x_0=t^{q_0a}(1+y)$ and $x_1=t^{q_1a}(1+O(y))$, and by weighted homogeneity $h(t,c)=t^eh(1,y)=h_0t^e(1+o(1))$. Therefore $F(\x)=c^{k+1}h(t,c)\ne0$ for $t$ large, $\log M(\x)=La\log t+o(1)$, and
\[
\log\PH(\x)=\bigl(q_0a+q_1a+e+(k+1)\omega\theta\bigr)\log t+O(1).
\]
Since $q_0a+q_1a+e=a(L+q_0+q_1)-(k+1)\omega=a(L+\nu)$, we obtain
\[
\GH(\x)\to\frac{L}{L+\nu+(k+1)\omega\theta/a}.
\]
At $\theta=0$ this is $\rho_{\w}$, and as $\theta\to1$ it tends to $L/(L+q_0+q_1)=\kappa_-$. So the limits fill $(\kappa_-,\rho_{\w}]$, and $\kappa_-\in\Lambda$ by (b).

(d) The pairs of Theorem~\ref{thm:intermediate} for a given $c\in[1/2,3)$ satisfy $\log M(\x)=3\log x_0+O(1)$, $\log x_1=\frac32\log x_0+O(1)$ and $\log|F(\x)|=c\log x_0+O(1)$, so $\GH(\x)\to3/(1+\frac32+c)=6/(5+2c)$. As $c$ runs through $[1/2,3)$ this runs through $(6/11,1]$, and $6/11=\kappa_-\in\Lambda$. The last assertion follows from (a).
\end{proof}

\begin{exam}\label{ex:danilov}
Danilov's family \cite{Dan82, Elk00} rests on the identity
\[
x_0^3-w(t)\bigl(5^6t^2-5^3\cdot123\,t+3781\bigr)^2=27(2t-1),\qquad x_0=5^5t^2-3000t+719,
\]
with $w(t)=5^3t^2-114t+26=(2t-1)^2+(11t-5)^2$. The values of $t$ for which $w(t)=s^2$ is a square come from a Pell equation, and for these $\x=(x_0,s(5^6t^2-5^3\cdot123\,t+3781))$ is a coprime pair with $0<|x_0^3-x_1^2|<|\x|_{(2,3)}$ for $|t|$ large \cite[Proposition 5.18]{Sal26}. In the notation of Proposition~\ref{prop:homdanilov} this is the case $u=2t-1$, $v=11t-5$ and $\lambda=1$, which gives the coprimality again; here $t$ is odd, since otherwise $u$ and $v$ would both be odd and $u^2+v^2\equiv2\pmod4$. For $\w=(2,3)$ and $\rr=(1,1)$, these pairs have $|F|\asymp|\x|_{\w}$, hence $\GH\to6/(5+1)=1$. Table~\ref{tab:danilov} lists the first three members; the power gains decrease towards $1$. Under the $abc$ conjecture, $G_aG_p\le1+o(1)$ for either product, while $\GS\ge\GH\to1$, so all four gains tend to $1$ (compare \cite[Question 6.1]{LM26a}). The extremal examples for Hall's conjecture are thus extremal for the approximation gain and show no persistent radical compression.

\begin{table}[ht]
\centering
\begin{tabular}{rrcccc}
\toprule
$t$ & digits of $x_0$ & $\GH$ & $G_p$ rel.\ $\PH$ & $\GS$ & $G_p$ rel.\ $\PS$\\
\midrule
$-5$ & $5$ & $1.0009$ & $1.0920$ & $1.0694$ & $1.0221$\\
$10150883$ & $18$ & $1.0003$ & $1.0341$ & $1.0283$ & $1.0059$\\
$-18885696671341$ & $31$ & $1.0002$ & $1.0196$ & $1.0163$ & $1.0034$\\
\bottomrule
\end{tabular}
\caption{Gains of the first three members of Danilov's family, $\w=(2,3)$, $\rr=(1,1)$. The member $t=-5$ is $x_0=93844$, with $x_0^3-x_1^2=-297$.}
\label{tab:danilov}
\end{table}
\end{exam}

\begin{rem}\label{rem:simpler}
For $\w=(2,3)$, the first case of Proposition~\ref{prop:lacunary}, with $b=2c'$, gives the pairs $\x=(t^2+2b,t(t^2+3b))$; for $t$ odd and $b$ a power of $2$ they are coprime and satisfy $F(\x)=3b^2t^2+8b^3$, and with $b\asymp t^{2\theta}$ they give the exponents $1+2\theta\in[1,3)$ of Theorem~\ref{thm:intermediate} directly. The second case gives the exponents in $[3/4,3)$, through $(t^4+4c't)^3-(t^6+6c't^3+6c'^2)^2=-4c'^3(2t^3+9c')$. Among the constructions of this paper, only Danilov's identity reaches the exponents in $[1/2,3/4)$.
\end{rem}

\section{Frey pairs and the weighted Belyi map}\label{sec:frey}

Let $a+b=c$ be a coprime triple with $a\ne b$, and put $N=\rad(abc)$. Following \cite[Section 5]{Sal26}, define
\[
X_1=a^2-ac+c^2,\qquad Y_1=(a+c)(a-2c)(2a-c),\qquad e=\gcd(X_1,Y_1),\qquad\xi=X_1/e,\qquad\eta=Y_1/e.
\]
We call $(\xi,\eta)$ the \emph{Frey pair} of the triple and $e$ its \emph{index}. These integers come from the function $J(\lambda)=4(\lambda^2-\lambda+1)^3/(27\lambda^2(\lambda-1)^2)$ evaluated at $\lambda=a/c$, and for the Frey curve $E\colon y^2=x(x-a)(x+b)$ one has $c_4(E)=16X_1$, $c_6(E)=-32Y_1$ and $\Delta(E)=16a^2b^2c^2$.

\begin{lem}\label{lem:freypair}
Let $(\xi,\eta)$ be the Frey pair of a coprime triple $a+b=c$ with $a\ne b$, and let $e$ be its index.
\begin{enumerate}[(a)]
\item $4X_1^3-Y_1^2=27a^2b^2c^2$, and $Y_1=-(2a+b)(a+2b)(a-b)$.
\item $e$ divides $27$, $\gcd(\xi,\eta)=1$, $\xi\eta\ne0$, and $\zeta:=4e\xi^3-\eta^2=27a^2b^2c^2/e^2\ne0$.
\item $v_p(\zeta)=2v_p(abc)$ for every prime $p\ne3$; hence $N/3\le\rad\zeta\le3N$.
\item $\tfrac34c^2\le X_1<c^2$ and $c^2|a-b|<|Y_1|<4c^2|a-b|$.
\item Each pair $(\xi,\eta)$ is the Frey pair of only finitely many triples.
\end{enumerate}
\end{lem}

\begin{proof}
(a) With $s=a$ and $t=c$ one has the identity $4(s^2-st+t^2)^3-((s+t)(s-2t)(2s-t))^2=27s^2t^2(s-t)^2$, and $s-t=-b$. The second formula follows from $a+c=2a+b$, $a-2c=-(a+2b)$ and $2a-c=a-b$. (b) The resultant of $s^2-s+1$ and $(s+1)(s-2)(2s-1)$ equals $27$, so for coprime $a,c$ the greatest common divisor of $X_1$ and $Y_1$ divides $27$. Then $\xi,\eta$ are coprime, $\xi>0$ by (d), $\eta\ne0$ since $a\ne b$, and $\zeta=(4X_1^3-Y_1^2)/e^2$. (c) follows from (b), since $e$ is a power of $3$. (d) $X_1=c^2-ab$ and $1\le ab\le c^2/4$; moreover $c<2a+b<2c$ and $c<a+2b<2c$. (e) By (d), $c^2\le\frac43X_1\le36\xi$.
\end{proof}

\begin{thm}\label{thm:freylaw}
Let $a+b=c$ be a coprime triple with $a\ne b$, let $(\xi,\eta)$ be its Frey pair and $e$ its index, and put $M=\max\{|\xi|^3,\eta^2\}$ and $\PS=|\xi\eta|\rad(4e\xi^3-\eta^2)$. Then
\begin{align*}
-6\log6&\le\log M-6\log c<\log16,\\
-\log2916&<\log\PS-\bigl(4\log c+\log|a-b|+\log N\bigr)<\log12.
\end{align*}
\end{thm}

\begin{proof}
By Lemma~\ref{lem:freypair}(d) and $e\le27$, we have $M\ge\xi^3\ge(X_1/27)^3\ge(c^2/36)^3=c^6/6^6$, and $M\le\max\{X_1^3,Y_1^2\}<\max\{c^6,16c^4(a-b)^2\}\le16c^6$, because $|a-b|<c$. Next,
\[
|\xi\eta|=\frac{X_1|Y_1|}{e^2}\in\Bigl(\frac{c^4|a-b|}{972},\,4c^4|a-b|\Bigr),
\]
using $e^2\le729$ for the lower bound and $e\ge1$ for the upper one. Lemma~\ref{lem:freypair}(c) gives $N/3\le\rad(4e\xi^3-\eta^2)\le3N$, and the second chain of inequalities follows since $972\cdot3=2916$.
\end{proof}

Write $X=\log c/\log N$ for the quality of the triple and $\mu=\log|a-b|/\log c\in[0,1)$. Theorem~\ref{thm:freylaw} gives
\[
\GS(\xi,\eta)=\frac{6\log c+O(1)}{(4+\mu)\log c+\log N+O(1)}
\]
with absolute implied constants, where $\GS$ refers to the weights $(2,3)$ and the target $(1,4e)$. Since $N<c^3$, the quality satisfies $X>1/3$, and we obtain the following.

\begin{cor}\label{cor:freylimit}
Along any sequence of coprime triples with $c\to\infty$, $X\to X_\infty<\infty$ and $\mu\to\mu_\infty$, one has
\[
\GS(\xi,\eta)\to\frac{6X_\infty}{(4+\mu_\infty)X_\infty+1}.
\]
In particular, if $a\le c^{1-\eta_0}$ for a fixed $\eta_0>0$, or more generally if $|a-b|\ge c^{1-o(1)}$, then $\GS(\xi,\eta)=6X/(5X+1)+o(1)$.
\end{cor}

The map $X\mapsto6X/(5X+1)$ is increasing, sends $1$ to $1$, and sends $[1,\infty)$ onto $[1,6/5)$. The upper limit $6/5$ is the constant $\kappa_+$ for $\w=(2,3)$. Table~\ref{tab:frey} compares the stacky gain of the Frey pair with the limit of Corollary~\ref{cor:freylimit} for the six triples of \cite[Table~1]{LM26b}, namely the five triples of largest known quality and a triple of Nitaj. The differences are of the size predicted by the bounded terms in Theorem~\ref{thm:freylaw}.

\begin{table}[ht]
\centering
\begin{tabular}{lccccc}
\toprule
Triple & $X$ & $\mu$ & $\GS(\xi,\eta)$ & $\dfrac{6X}{(4+\mu)X+1}$\\
\midrule
$2+3^{10}\cdot109=23^5$ & $1.6299$ & $1.0000$ & $1.0761$ & $1.0688$\\
$11^2+3^2\cdot5^6\cdot7^3=2^{21}\cdot23$ & $1.6260$ & $1.0000$ & $1.0750$ & $1.0686$\\
$19\cdot1307+7\cdot29^2\cdot31^8=2^8\cdot3^{22}\cdot5^4$ & $1.6235$ & $1.0000$ & $1.0716$ & $1.0684$\\
$283+5^{11}\cdot13^2=2^8\cdot3^8\cdot17^3$ & $1.5808$ & $1.0000$ & $1.0702$ & $1.0652$\\
$1+2\cdot3^7=5^4\cdot7$ & $1.5679$ & $0.9999$ & $1.0778$ & $1.0643$\\
$13\cdot19^6+2^{30}\cdot5=3^{13}\cdot11^2\cdot31$ & $1.5270$ & $0.9898$ & $1.0656$ & $1.0629$\\
\bottomrule
\end{tabular}
\caption{Stacky gains of Frey pairs for triples of large quality. In all six cases the index is $e=1$.}
\label{tab:frey}
\end{table}

\begin{thm}\label{thm:transfer}
\begin{enumerate}[(a)]
\item Let $1\le\kappa<6/5$. If $\wabc(3,2;4e,-1)$ holds with exponent $\kappa$ for each $e\in\{1,3,9,27\}$, then the $abc$ inequality holds with exponent $\kappa/(6-5\kappa)$.
\item Let $0<\gamma\le1$. Suppose that for each $e\in\{1,3,9,27\}$ and every $\epsilon>0$,
\[
\rad(4e\xi^3-\eta^2)\gg_{\epsilon}|(\xi,\eta)|_{(2,3)}^{\gamma-\epsilon}
\]
for all coprime $(\xi,\eta)$ with $\xi\eta(4e\xi^3-\eta^2)\ne0$. Then the $abc$ inequality holds with exponent $1/\gamma$.
\end{enumerate}
\end{thm}

\begin{proof}
Only the triple $1+1=2$ has $a=b$, so we may use Frey pairs.

(a) Let $\epsilon>0$ with $\kappa+\epsilon<6/5$. Applying the hypothesis to the Frey pair of a triple and using Theorem~\ref{thm:freylaw} together with $|a-b|<c$, we get
\[
6\log c-6\log6\le\log K_\epsilon+(\kappa+\epsilon)\bigl(5\log c+\log N+\log12\bigr).
\]
Hence $(6-5\kappa-5\epsilon)\log c\le(\kappa+\epsilon)\log N+C_\epsilon$, that is, $c\ll_\epsilon N^{(\kappa+\epsilon)/(6-5\kappa-5\epsilon)}$. As $\epsilon\to0$ the exponent tends to $\kappa/(6-5\kappa)$.

(b) By Lemma~\ref{lem:freypair}(d), $|(\xi,\eta)|_{(2,3)}\ge|\xi|^{1/2}\ge(X_1/27)^{1/2}\ge c/6$, and $\rad(4e\xi^3-\eta^2)\le3N$ by Lemma~\ref{lem:freypair}(c). Hence $3N\gg_\epsilon(c/6)^{\gamma-\epsilon}$, which gives $c\ll_\epsilon N^{1/(\gamma-\epsilon)}$.
\end{proof}

For $\kappa=1$ and $\gamma=1$, Theorem~\ref{thm:transfer} recovers \cite[Proposition 5.15 and Corollary 5.16]{Sal26}, and with the implication from $abc$ to $\wabc$ it shows that $abc$ is equivalent to the four inequalities $\wabc(3,2;4e,-1)$. In terms of the Frey curve, $M$ is comparable to $\max\{|c_4|^3,c_6^2\}$ and $\rad(4e\xi^3-\eta^2)$ to the conductor, up to bounded powers of $2$ and $3$. Theorem~\ref{thm:freylaw} therefore compares the weighted $abc$ inequality on Frey pairs with the modified Szpiro inequality $\max\{|c_4|^3,c_6^2\}\ll N_E^{6+\epsilon}$, which is equivalent to $abc$ \cite{Oes88}. For triples with $|a-b|\ge c^{1-o(1)}$ both amount to $X\le1+o(1)$, and an exponent $\kappa$ in the former corresponds to the exponent $6\kappa/(6-5\kappa)$ in place of $6$ in the latter.

\begin{rem}\label{rem:auxiliary}
The term $\log|a-b|$ in Theorem~\ref{thm:freylaw} reflects the fact that $J$ takes the value $1$ at $\lambda=1/2$, where $\eta$ vanishes. For triples with $|a-b|=c^{\mu}$ and $\mu<1$, the bound $\GS(\xi,\eta)\le1+\epsilon$ becomes $N\gg c^{2-\mu-O(\epsilon)}$. The $abc$ inequality for the auxiliary triple $(a-b)^2+4ab=c^2$, after removal of a common factor dividing $4$, gives $N\gg_\epsilon c^{2-\epsilon}/\rad(a-b)\ge c^{2-\mu-\epsilon}$, which implies this bound. For such triples the weighted inequality on the Frey pair is thus governed by the auxiliary triple, and not by $a+b=c$, for which $abc$ only asks for $N\gg c^{1-\epsilon}$.
\end{rem}

\section{Function fields}\label{sec:ff}

Let $\mathbf k$ be an algebraically closed field of characteristic $0$ and $\w=(q_0,q_1)$ a pair of coprime positive integers. Let $f,g\in\mathbf k[t]$ be coprime and not both constant, let $b\in\mathbf k^*$, and assume $h=f^{q_1}-bg^{q_0}\ne0$. Write $n_0(\cdot)$ for the number of distinct zeros in $\mathbf k$, and put
\[
M=\max\{q_1\deg f,q_0\deg g\},\qquad P=\deg f+\deg g+n_0(h),\qquad N=n_0(fgh).
\]
These are the degree analogues of $\log M(\x)$, $\log\PS(\x)$ and $\log\rad(x_0x_1F)$. Note that $\deg h\le M$ and $N\le P$. We put $G_a=M/P$ and $G_p=P/N$.

\begin{thm}\label{thm:ff}
In this situation:
\begin{enumerate}[(a)]
\item $G_aG_p=M/N\le1-1/N$ and $G_p\ge1$; hence $G_a\le1-1/P$ and $n_0(h)\ge(L-q_0-q_1)d+1$, where $d=\max\{\deg f/q_0,\deg g/q_1\}$.
\item $G_a=1-1/P$ if and only if $f$ and $g$ are squarefree and the rational function $\varphi=f^{q_1}/(bg^{q_0})$ is unramified outside $\{0,1,\infty\}$ with $\varphi(\infty)\in\{0,1,\infty\}$. In this case $G_p=1$, and every zero of $f$ (resp.\ $g$) is a point of $\varphi^{-1}(0)$ (resp.\ $\varphi^{-1}(\infty)$) with ramification index $q_1$ (resp.\ $q_0$).
\item If the conditions of (b) hold and $\deg h<q_1\deg f=q_0\deg g$, then $\psi=\varphi/(\varphi-1)$ has all ramification indices equal to $q_1$ over $0$ and to $q_0$ over $1$, and $\psi^{-1}(\infty)$ consists of the zeros of $h$ and the point $\infty$. Thus, if $q_0,q_1\ge2$, the map $\psi$ is a weighted Belyi map of signature $(q_1,q_0)$ for $\psi^{-1}(\infty)$ in the sense of \cite[Definition 5.12]{Sal26}, with $\bQ$ replaced by $\mathbf k$.
\end{enumerate}
\end{thm}

\begin{proof}
Put $A=f^{q_1}$ and $B=bg^{q_0}$. They are coprime, and $D=\deg\varphi=\max\{\deg A,\deg B\}=M$. The finite points of $\varphi^{-1}(0)$, $\varphi^{-1}(1)$ and $\varphi^{-1}(\infty)$ are the zeros of $f$, $h$ and $g$ respectively. Let $\epsilon_\infty=1$ if $\varphi(\infty)\in\{0,1,\infty\}$ and $\epsilon_\infty=0$ otherwise. By the Riemann--Hurwitz formula,
\[
2D-2=\sum_z(e_z-1)\ge\sum_{y\in\{0,1,\infty\}}\bigl(D-\#\varphi^{-1}(y)\bigr)=3D-N-\epsilon_\infty,
\]
with equality if and only if $\varphi$ is unramified outside $\{0,1,\infty\}$. Hence $M\le N+\epsilon_\infty-2\le N-1$, with $M=N-1$ if and only if $\epsilon_\infty=1$ and $\varphi$ is unramified outside $\{0,1,\infty\}$. This is the Mason--Stothers inequality \cite{Mas84, Sto81} in the present case.

(a) The first inequality is $M\le N-1$, and $G_p\ge1$ is $N\le P$. Then $G_a=M/P\le(N-1)/P\le(P-1)/P$. For the last claim, $M=Ld$ and $\deg f+\deg g\le(q_0+q_1)d$, so $Ld\le N-1\le n_0(h)+(q_0+q_1)d-1$.

(b) Equality $G_a=1-1/P$ holds if and only if $M=N-1$ and $N=P$. The second condition says $n_0(f)=\deg f$ and $n_0(g)=\deg g$, that is, $f$ and $g$ are squarefree; the first is the equality case above. Then $G_p=P/N=1$, and the ramification index of $\varphi$ at a simple zero of $f$ is $q_1$, at a simple zero of $g$ it is $q_0$.

(c) If $\deg h<\deg A=\deg B$, the leading coefficients of $A$ and $B$ agree, so $\varphi(\infty)=1$ and $\infty$ is not a zero of $f$ or $g$. The Möbius transformation $z\mapsto z/(z-1)$ fixes $0$ and exchanges $1$ and $\infty$, which gives the description of $\psi$.
\end{proof}

\begin{exam}\label{ex:dsz}
For $\w=(2,3)$ and $b=1$, Stothers and Zannier proved that for every $\delta\ge1$ there are $f,g\in\CC[t]$ with $\deg f=2\delta$, $\deg g=3\delta$ and $\deg(f^3-g^2)=\delta+1$ \cite{Sto81, Zan95}, the case $\delta=1$ being $(t^2+2)^3-(t^3+3t)^2=3t^2+8$. Such $f$ and $g$ are coprime by Davenport's argument \cite{Dav65}. With $h=f^3-g^2$ one has $g(3f'g-2fg')=fh'-3f'h$, and the right-hand side has degree at most $3\delta$, so $3f'g-2fg'$ is a constant. It is nonzero, for otherwise $f^3/g^2$ would be constant and $h$ would be $0$ or of degree $6\delta$. A common zero of $f$ and $g$ would be a zero of $3f'g-2fg'$. Here $M=6\delta$, and $N\le P\le2\delta+3\delta+\delta+1=6\delta+1$, while $N\ge M+1$ by Theorem~\ref{thm:ff}(a). Hence $N=P=6\delta+1$, so $f$, $g$ and $f^3-g^2$ are squarefree, $G_p=1$ and $G_a=6\delta/(6\delta+1)$. These are the Davenport extremal pairs \cite{Dav65, Sto81}, and Theorem~\ref{thm:ff}(c) identifies them with weighted Belyi maps of signature $(3,2)$.
\end{exam}

\section{The weights \texorpdfstring{$(2,5)$}{(2,5)}}\label{sec:danilov}

For $\w=(2,5)$ and $\rr=(1,1)$, the inequality \eqref{eq:hall} asks for $|x_0^5-x_1^2|\gg x_0^{3/2-\epsilon}$, while Proposition~\ref{prop:lacunary} gives coprime pairs with $|x_0^5-x_1^2|\asymp x_0^{5/3}$, the exponent of \cite{Dan89, BS10}. In this section we study families of Danilov type that would attain the exponent $3/2$.

\subsection{Identities of Danilov's shape}
Danilov's family in Example~\ref{ex:danilov} rests on a polynomial identity $f^3-wg^2=h$ over $\Q$ with $\deg f=\deg w=2$ and $\deg h=1$. After an affine change of variable and a rescaling of $g$ and $w$ it reads
\begin{equation}\label{eq:danilovnormal}
\Bigl(t^2-\frac5{36}\Bigr)^3-\Bigl(t^2+t+\frac5{18}\Bigr)\Bigl(t^2-\frac t2+\frac1{36}\Bigr)^2=\frac{12t-5}{1728}.
\end{equation}
Combined with a Pell equation that makes $w(t)$ a square, as in Example~\ref{ex:danilov}, an identity of this shape for the weights $(2,k)$ would be expected to give infinitely many coprime pairs with $|x_0^k-x_1^2|\ll|\x|_{(2,k)}^{k-2}$, the exponent $L-q_0-q_1$ for $\w=(2,k)$. The following result, which is Theorem~E(c), shows that the shape does not extend over $\Q$ to the next three odd values of $k$.

\begin{prop}\label{prop:danilovshape}
Let $k\ge3$ be odd, and let $f,w,g,h\in\Q[t]$ satisfy $f^k-wg^2=h\ne0$ with $\deg f=\deg w=2$, $\deg h\le k-2$, and $f^k$ coprime to $wg^2$.
\begin{enumerate}[(a)]
\item Then $\deg h=k-2$, the polynomials $f$, $w$, $g$, $h$ are squarefree and pairwise coprime, and after an affine change of variable over $\Q$ and a rescaling one may assume $f=t^2+c$ and $w=t^2+t+w_0$ with $c,w_0\in\Q$.
\item The pair $(c,w_0)$ is a common zero of the coefficients of $t^{-1}$ and $t^{-2}$ in the Laurent expansion of $f^{k/2}w^{-1/2}$ at $t=\infty$, and $g$ is, up to sign, the polynomial part of this expansion.
\item For $k=3$ the only solution is $(c,w_0)=(-5/36,5/18)$, which gives \eqref{eq:danilovnormal}. For $k=5$, $c$ is a root of the irreducible polynomial $32000c^3+15225c^2+2450c+147$. For $k=7$ and $k=9$, $c$ is a root of an irreducible polynomial over $\Q$ of degree $6$ and $10$ respectively. In particular no such identity exists over $\Q$ for $k\in\{5,7,9\}$.
\end{enumerate}
\end{prop}

\begin{proof}
(a) Put $A=f^k$, $B=wg^2$, $C=h$; they are pairwise coprime, and $\deg A=\deg B=2k$ since $\deg h<2k$, so $\deg g=k-1$. By the Mason--Stothers theorem,
\[
2k\le n_0(fwgh)-1\le2+2+(k-1)+\deg h-1,
\]
so $\deg h\ge k-2$. Hence $\deg h=k-2$, all inequalities are equalities, and $f,w,g,h$ are squarefree and pairwise coprime. Dividing by a suitable constant and replacing $g$ by a rational multiple, we may assume that $f$ and $w$ are monic: if $f$ has leading coefficient $f_2$, replace $f$ by $f/f_2$, $w$ by $w/f_2$ and $g$ by $g/f_2^{(k-1)/2}$; then the leading coefficient of $w$ is the inverse of a rational square, and we rescale $g$ and $w$ accordingly. A translation of $t$ gives $f=t^2+c$. Suppose that the linear coefficient of $w$ is $0$, so that $f$ and $w$ are even. Writing $g^-(t)=g(-t)$ and $h^-(t)=h(-t)$, we get $w(g^2-(g^-)^2)=h^--h$. If $g^2\ne(g^-)^2$, then one of $g\pm g^-$ has degree $k-1$, so the left-hand side has degree at least $k+1$, while the right-hand side has degree at most $k-2$. Hence $g^2=(g^-)^2$ and $h$ is even, so $\deg h$ is even; since $k-2$ is odd this contradicts $\deg h=k-2$. A rescaling $t\mapsto\lambda t$ with $\lambda\in\Q^*$, followed by the normalizations above, makes the linear coefficient of $w$ equal to $1$.

(b) In $\Q((t^{-1}))$ we have $gw^{1/2}=f^{k/2}(1-hf^{-k})^{1/2}$ for suitable choices of square roots, and $hf^{-k}=O(t^{-k-2})$. Hence $g=\pm f^{k/2}w^{-1/2}+O(t^{-3})$, which gives both assertions.

(c) The two coefficients in (b) are explicit polynomials in $c$ and $w_0$, obtained from the binomial series of $(1+ct^{-2})^{k/2}$ and $(1+t^{-1}+w_0t^{-2})^{-1/2}$. Eliminating $w_0$ by a resultant gives a nonzero polynomial in $c$. For $k=3$ it is linear with root $c=-5/36$, and then $w_0=5/18$ and $g=t^2-t/2+1/36$. For $k=5$ its only factor of positive degree is the cubic above, which has no rational root and is therefore irreducible. For $k=7$ and $k=9$ the resultant is irreducible of degree $6$ and $10$. In each case every common zero has $c$ among the roots of the stated polynomial, since a common zero of two polynomials in $w_0$ is a zero of their resultant.
\end{proof}

For $k=5$ the cubic has exactly one real root, $c\approx-0.229149$, and the corresponding identity over $\R$ has $w_0\approx0.316839$ and $\deg h=3$. The degrees $1,3,6,10$ for $k=3,5,7,9$ equal $(k^2-1)/8$, which suggests that these identities form a single Galois orbit of size $(k^2-1)/8$ for every odd $k$. Identities with $\deg w=2$ and $\deg f>2$, which would also lead to Pell equations, are not excluded by Proposition~\ref{prop:danilovshape}.

For $k=5$ the next shape has $\deg f=4$ and $\deg w=2$. The Mason--Stothers argument of Proposition~\ref{prop:danilovshape}(a) then forces $\deg g=9$ and $\deg h\ge6$, and an identity with $\deg h=6$ would again give the exponent $L-q_0-q_1=3$ after a Pell substitution. If $w$ has a linear term after the translation that removes the cubic term of $f$, the normalizations of Proposition~\ref{prop:danilovshape}(a) give $f=t^4+a_2t^2+a_1t+a_0$ and $w=t^2+t+b_0$, and the identity amounts to the vanishing of the coefficients of $t^{-1},\dots,t^{-4}$ in the Laurent expansion of $f^{5/2}w^{-1/2}$, four equations in four unknowns. Newton's method from several thousand random starting points found $17$ solutions with $f$ coprime to $w$. Four of them are real, and these have $\deg h=6$; refined to $55$ digits, none of them has coordinates that are rational numbers of small height. We have not shown that this list of solutions is complete, so we do not state a result. Such identities would give maps as in Theorem~\ref{thm:formfamilies} with $d=4$ that factor through a map of degree $2$. For $k=3$ the same computation found two such identities, defined over $\Q(\sqrt5)$ and conjugate to each other.

\subsection{Families given by binary forms}
In the coordinates $u=m^2-n^2$, $v=2mn$ of Section~\ref{sec:hall}, the pairs of Proposition~\ref{prop:homdanilov} are the values at coprime integer points of the binary forms $F(m,n)=X(m^2-n^2,2mn)$ and $G(m,n)=(m^2+n^2)\,Y(m^2-n^2,2mn)$ of degrees $4$ and $6$, where $X$ and $Y$ are the quadratic forms of Proposition~\ref{prop:homdanilov}, and
\[
F^3-G^2=27(m^2-n^2)\lambda(m,n)^5,\qquad\lambda(m,n)=-11m^2+4mn+11n^2.
\]
Danilov's family consists of the points where $\lambda(m,n)=\pm1$. The next theorem shows that this structure is forced, for all weights, on families given by binary forms whose exponent is close to $L-q_0-q_1$. For such a family $|F(m,n)|$ is of size $M^{1/q_1}$, where $M=\max\{|F|^{q_1},|G|^{q_0}\}$, so the bound in \eqref{eq:nubound} below is $M^{1-1/q_0-1/q_1+\nu/L}$ up to constants; in the normalization of \cite{BS10}, $\nu$ is an upper bound for the excess $\gamma$ attained by the family.

\begin{thm}\label{thm:formfamilies}
Let $\w=(q_0,q_1)$ be coprime weights with $q_0,q_1\ge2$, let $d\ge1$ and $0\le\nu<1/d$, and let $F,G\in\Q[m,n]$ be coprime binary forms of degrees $q_0d$ and $q_1d$. Suppose that infinitely many coprime pairs $(m,n)\in\Z^2$ satisfy
\begin{equation}\label{eq:nubound}
0<|F(m,n)^{q_1}-G(m,n)^{q_0}|\le C|F(m,n)|^{(L-q_0-q_1+\nu)/q_0}
\end{equation}
for some constant $C$. Then $d(q_0+q_1)$ is even, $F$ and $G$ are squarefree, and $F^{q_1}-G^{q_0}=\Lambda^aH$ with $a=d(q_0+q_1)/2$, where $\Lambda\in\Q[m,n]$ is an irreducible quadratic form whose discriminant is positive and not a square, and $H$ is a squarefree form of degree $d(L-q_0-q_1)$ prime to $\Lambda$. The map $\varphi=F^{q_1}/G^{q_0}\colon\P^1\to\P^1$ is unramified outside $\{0,1,\infty\}$, with ramification index $q_1$ at each point over $0$, $q_0$ at each point over $\infty$, $a$ at the two zeros of $\Lambda$, and $1$ at the zeros of $H$.
\end{thm}

\begin{proof}
Put $D=F^{q_1}-G^{q_0}$, a nonzero form of degree $Ld$. Since $F$ and $G$ are coprime, $D$ is coprime to $F$ and to $G$. Let $S$ be the infinite set of pairs in the hypothesis. Replacing $(m,n)$ by $(-m,-n)$ changes neither $|F|$ nor $|D|$. Passing to an infinite subset of $S$, exchanging $m$ and $n$ if necessary, and changing signs, we may assume that $n\ge1$ on $S$ and that $m/n$ tends to a real number $\alpha$; then $n\to\infty$ along $S$. Put $E=d(L-q_0-q_1+\nu)$.

If $D(\alpha,1)\ne0$, then $|D(m,n)|\asymp n^{Ld}$ on $S$, while $|F(m,n)|\ll n^{q_0d}$, so that $Ld\le E$; this is impossible because $\nu<1<q_0+q_1$. Hence $\alpha$ is a zero of $D(x,1)$, of some multiplicity $a\ge1$, and $\alpha$ is algebraic. As $D$ is coprime to $F$, we have $F(\alpha,1)\ne0$, so $|F(m,n)|\asymp n^{q_0d}$ and $|D(m,n)|\ll n^{E}$ on $S$. On the other hand $|D(m,n)|\asymp n^{Ld-a}|m-\alpha n|^a$ on $S$. If $\alpha\in\Q$, then $|m-\alpha n|$ is bounded below by the inverse of the denominator of $\alpha$ for all but at most one pair of $S$, so $Ld-a\le E$, that is, $a\ge d(q_0+q_1)-d\nu>d(q_0+q_1)-1$. If $\alpha\notin\Q$, Roth's theorem \cite{Rot55} gives $|m-\alpha n|\gg_\epsilon n^{-1-\epsilon}$ for every $\epsilon>0$, so $Ld-2a\le E$, that is, $2a\ge d(q_0+q_1)-d\nu>d(q_0+q_1)-1$; since both sides are integers, $2a\ge d(q_0+q_1)$. In this case all conjugates of $\alpha$ are zeros of $D(x,1)$ of multiplicity $a$, since $D$ has rational coefficients; let $e\ge2$ be the degree of $\alpha$.

The forms $F^{q_1}$, $G^{q_0}$ and $D$ are pairwise coprime and not all proportional. The Riemann--Hurwitz formula for $\varphi$, applied as in the proof of Theorem~\ref{thm:ff}, gives the homogeneous form of the Mason--Stothers inequality,
\[
Ld+2\le n_0(F)+n_0(G)+n_0(D),
\]
where $n_0$ is the number of distinct zeros in $\P^1(\CC)$, with equality if and only if $\varphi$ is unramified outside $\{0,1,\infty\}$. Since $n_0(F)\le q_0d$, $n_0(G)\le q_1d$ and $n_0(D)\le e+(Ld-ea)$, with $e=1$ if $\alpha\in\Q$, we get $e(a-1)\le d(q_0+q_1)-2$. For $\alpha\in\Q$ this gives $a\le d(q_0+q_1)-1$, a contradiction. Hence $\alpha\notin\Q$, and $2a\ge d(q_0+q_1)$ gives $\frac e2\bigl(d(q_0+q_1)-2\bigr)\le e(a-1)\le d(q_0+q_1)-2$. As $q_0+q_1\ge5$, this forces $e=2$ and $a\le d(q_0+q_1)/2$. Therefore $a=d(q_0+q_1)/2$, the number $d(q_0+q_1)$ is even, and all the inequalities above are equalities: $n_0(F)=q_0d$, $n_0(G)=q_1d$, and $D=\Lambda^aH$, where $\Lambda\in\Q[m,n]$ is the irreducible quadratic form vanishing at $(\alpha,1)$ and $H$ has $Ld-2a=d(L-q_0-q_1)$ distinct zeros, none of them a zero of $\Lambda$. The discriminant of $\Lambda$ is positive and not a square because $\alpha$ is real and irrational. Equality in the Riemann--Hurwitz formula gives the assertion on $\varphi$.
\end{proof}

For $\w=(2,5)$ and $\nu=0$ this is Theorem~E(a). Theorem~\ref{thm:formfamilies} also says that a family given by binary forms of degree $d$ either has excess at least $1/d$ in the sense of \cite{BS10} or comes from a Belyi map as above. In particular, improving the bound $\nu_{\w}$ of \cite[Theorem 1.3]{BS10} by binary forms of degree $d<1/\nu_{\w}$ requires such a Belyi map.

For $\w=(2,3)$ and $d=2$ the theorem gives $a=5$, which is the exponent of $\lambda$ in Danilov's family. The smallest case for $(2,5)$ is $d=2$, where $\varphi$ has degree $20$ and the fibre over $1$ consists of two points of index $7$ and six unramified points. This case can be settled completely.

\begin{prop}\label{prop:d2}
Let $F,G,\Lambda,H$ be binary forms over $\CC$ of degrees $4,10,2,6$, with $F$ and $G$ coprime, $\Lambda$ without repeated factors, and $F^5-G^2=\Lambda^7H\ne0$. After a linear change of variables taking the zeros of $\Lambda$ to $0$ and $\infty$, a scaling of the variable, and a replacement of $(F,G)$ by $(\nu^2F,\pm\nu^5G)$, the polynomials $f(x)=F(x,1)$ and $g(x)=G(x,1)$ satisfy $f(0)=g(0)=1$ and $f(x)=1+a_1x+a_2x^2+a_3x^3+x^4$, where $(a_1,a_2,a_3)$ or its image under $(a_1,a_2,a_3)\mapsto(ia_1,-a_2,-ia_3)$ satisfies one of the following.
\begin{enumerate}[(i)]
\item $a_3=-a_1$, $p=-a_1^2$ is a root of $p^3+400p^2+88800p+4096000$, and $1856000a_2=7p^3+1840p^2+170400p+3712000$.
\item $(a_1+a_3)^2=-56$, $a_1a_3=-264$ and $a_2=36$; equivalently $\{a_1,a_3\}=\{\sqrt{-14}+5\sqrt{10},\sqrt{-14}-5\sqrt{10}\}$ for a choice of the two square roots.
\end{enumerate}
Conversely, each of these points gives such forms. Up to isomorphism there are exactly four such maps $\varphi=F^5/G^2$: the three maps of type (i), which are conjugate over the cubic field of Proposition~\ref{prop:danilovshape} and satisfy $\varphi(-1/x)=\varphi(x)$, and one map of type (ii), which has trivial automorphism group.
\end{prop}

\begin{proof}
Since $F$, $G$ and $\Lambda^7H$ are pairwise coprime, neither $F$ nor $G$ vanishes at the zeros of $\Lambda$. After the change of variables, $\Lambda$ is a multiple of $mn$, and $f$ and $g$ have degrees $4$ and $10$ with $f(0)g(0)\ne0$, while $f^5-g^2=x^7h(x)$ with $\deg h\le6$. Scaling $x$ and $(F,G)$ we reach $f(0)=1$ and leading coefficient $1$; then $g(0)^2=1$ and the leading coefficient $\varepsilon$ of $g$ satisfies $\varepsilon^2=1$, and changing the sign of $G$ gives $g(0)=1$. The substitution $x\mapsto ix$ preserves these normalizations, changes $(a_1,a_2,a_3)$ as stated and replaces $\varepsilon$ by $-\varepsilon$, so we may assume $\varepsilon=1$.

The condition $x^7\mid f^5-g^2$ says that $g\equiv f^{5/2}\pmod{x^7}$, with the branch equal to $1$ at $0$, and the condition $\deg(f^5-g^2)\le13$ says that the coefficients of $x^{10},\dots,x^4$ in $g$ agree with those of the expansion of $x^{10}(x^{-4}f)^{5/2}$ at $x=\infty$, with leading coefficient $1$. Denote by $P_j(a_1,a_2,a_3)$ the coefficient of $x^j$ in $(1+a_1x+a_2x^2+a_3x^3+x^4)^{5/2}$. The coefficients of $g$ in degrees $4,5,6$ are then determined twice, and the conditions are
\[
E_4=P_4(a)-P_6(a^*)=0,\qquad E_5=P_5(a)-P_5(a^*)=0,\qquad E_6=P_6(a)-P_4(a^*)=0,
\]
with $a=(a_1,a_2,a_3)$ and $a^*=(a_3,a_2,a_1)$. Conversely a solution of these equations determines $g$, and $f^5-g^2$ is then divisible by $x^7$ and of degree at most $13$. The substitution $x\mapsto-x$ replaces $(a_1,a_3)$ by $(-a_1,-a_3)$ and multiplies $P_j$ by $(-1)^j$, and $x\mapsto1/x$ exchanges $a$ and $a^*$. Hence the exchange of $a_1$ and $a_3$ changes the signs of $E_5$ and $E_4+E_6$, which are therefore divisible by $a_1-a_3$; moreover $(E_4+E_6)/(a_1-a_3)$ is invariant under this exchange and changes sign under $(a_1,a_3)\mapsto(-a_1,-a_3)$, so it vanishes on $a_3=-a_1$ and is divisible by $a_1+a_3$.

If $a_1=a_3$, then the system reduces to $E_4-E_6=0$, which on this locus is a nonzero multiple of $(4a_2-a_1^2-8)^3$. Then $f=(1+a_1x/2+x^2)^2$ and $g=(1+a_1x/2+x^2)^5$, so $f^5=g^2$, which is excluded. Otherwise the remaining equations are symmetric under $(a_1,a_3)\mapsto(a_3,a_1)$ and under $(a_1,a_3)\mapsto(-a_1,-a_3)$, and can be written in terms of $s=(a_1+a_3)^2$, $p=a_1a_3$ and $a_2$. A Gröbner basis computation shows that their common zeros with $a_1\ne a_3$ are exactly the points in (i), where $a_1+a_3=0$, and the point $(s,p,a_2)=(-56,-264,36)$ of (ii). One checks directly that these points satisfy $E_4=E_5=E_6=0$ and give $\deg(f^5-g^2)=13$, $x^8\nmid f^5-g^2$, with $f$, $g$ and $h$ squarefree; for (ii) the polynomial $f^5-g^2$ is $x^7$ times a polynomial of degree $6$ with constant term $-78125\sqrt{10}$ for the choice $a_1=\sqrt{-14}+5\sqrt{10}$.

For a point in (i), $x^4f(-1/x)=f(x)$, and $x^{10}g(-1/x)$ satisfies the same conditions as $g$, so it equals $g$; hence $\varphi(-1/x)=\varphi(x)$, and $\varphi$ factors through $x\mapsto x-1/x$. Writing $f(x)=x^2f_1(x-1/x)$ and $g(x)=x^4(x^2+1)g_1(x-1/x)$ one obtains the identities of Proposition~\ref{prop:danilovshape} for $m=5$ with $w(t)=t^2+4$, and $p$ generates the same cubic field as the parameter $c$ there, since $413p=10624000c^2+3800300c+288260$ for corresponding roots. The quantity $a_1a_3$ does not change under the normalizations above, that is, under $x\mapsto\mu x$ with $\mu^4=1$ and $x\mapsto1/x$. It separates the four maps: it takes the three values of $p$ in case (i) and the value $-264$ in case (ii), which is not a root of the cubic. An automorphism of $\varphi$ preserves the two points of index $7$, so it acts as an element of the group of order $8$ generated by $x\mapsto ix$ and $x\mapsto1/x$, and in case (ii) no nontrivial element of this group fixes $f$ up to a constant factor.
\end{proof}

\begin{proof}[Proof of Theorem~E(b)]
Suppose that $F$ and $G$ are as in Theorem~\ref{thm:formfamilies} with $\w=(2,5)$, $\nu<1/2$ and $d=2$, and let $\alpha,\alpha'$ be the zeros of $\Lambda(x,1)$; they lie in a real quadratic field $K$. The linear change of variables $(m,n)=(\alpha m'+\alpha'n',\,m'+n')$ is defined over $K$ and takes $\Lambda$ to a multiple of $m'n'$. The resulting polynomial $\tilde f(x)=F(\alpha x+\alpha',x+1)=b_0+b_1x+\dots+b_4x^4$ has coefficients in $K\subset\R$ with $b_0b_4\ne0$. The normalization of Proposition~\ref{prop:d2} replaces $\tilde f(x)$ by $\tilde f(\mu x)/b_0$ with $\mu^4=b_0/b_4$, so
\[
a_1a_3=\frac{b_1b_3}{b_0b_4}\in K,\qquad a_1^4=\frac{b_1^4}{b_0^3b_4}\in K\subset\R.
\]
In case (i), $a_1a_3=p$ generates a cubic field, which is impossible. In case (ii), $a_1^4$ is one of $(236\pm20\sqrt{-35})^2=41696\pm9440\sqrt{-35}$, which are not real. The substitution $(a_1,a_2,a_3)\mapsto(ia_1,-a_2,-ia_3)$ does not change $a_1a_3$ or $a_1^4$. Hence no such $F$ and $G$ exist.
\end{proof}

The proof shows slightly more: the map of type (ii) has no model over $\R$ in which its two points of index $7$ are real, since the argument only used $K\subset\R$. For $d=4$ the maps have degree $40$, and their weighted number is $277/4$ (Table~\ref{tab:belyi}); we have not determined them. Theorem~E(b) has the following consequence for exponents between $3/2$ and $5/3$.

\begin{cor}\label{cor:below53}
Let $F,G\in\Q[m,n]$ be coprime binary forms of degrees $2d$ and $5d$, and suppose that infinitely many coprime pairs $(m,n)\in\Z^2$ satisfy $0<|F(m,n)^5-G(m,n)^2|\le C|F(m,n)|^c$ for some constants $C$ and $c<5/3$. Then $d\ge4$.
\end{cor}

\begin{proof}
Since $|F(m,n)|\to\infty$ along the pairs, we may replace $c$ by $\max\{c,3/2\}$. Put $\nu=2c-3$, so that $0\le\nu<1/3$ and $(L-q_0-q_1+\nu)/q_0=c$ for $\w=(2,5)$. If $d\le3$, then $\nu<1/d$, and Theorem~\ref{thm:formfamilies} shows that $7d$ is even, so $d=2$, and that $F$ and $G$ have the structure excluded in the proof of Theorem~E(b).
\end{proof}

The exponent $5/3$ itself is attained with $d=3$, by the homogenization $(m^6+4mn^5,\,m^{15}+10m^{10}n^5+30m^5n^{10}+20n^{15})$ of the polynomials in Section~\ref{sec:lacsearch}, for which $F^5-G^2=-4n^{20}(5m^{10}+44m^5n^5+100n^{10})$ vanishes to order $20$ at the rational point $(1,0)$.

\subsection{Other weights}\label{sec:otherweights}
By Theorem~\ref{thm:formfamilies}, a family given by binary forms of degree $d$ whose excess is less than $1/d$ requires a Belyi map of degree $Ld$ with ramification
\[
q_1^{q_0d}\ \text{over }0,\qquad q_0^{q_1d}\ \text{over }\infty,\qquad a^2\,1^{d(L-q_0-q_1)}\ \text{over }1,\qquad a=\frac{d(q_0+q_1)}2,
\]
having a model over $\Q$ whose two points of index $a$ are conjugate over a real quadratic field. Table~\ref{tab:belyi} lists the weighted numbers $\sum1/|\mathrm{Aut}(\varphi)|$ of the maps over $\CC$ with this ramification for some small weights and degrees. For $\w=(2,3)$ and $d=2$ there is exactly one such map, with an automorphism of order $2$; it is the map $F^3/G^2$ of Danilov's family, and its uniqueness shows that its field of moduli is $\Q$. For $\w=(2,5)$ and $d=2$ the four maps were determined in Proposition~\ref{prop:d2}.

\begin{table}[ht]
\centering
\begin{tabular}{cccc}
\toprule
$\w$ & $d$ & degree $Ld$ & $\sum1/|\mathrm{Aut}(\varphi)|$\\
\midrule
$(2,3)$ & $2$ & $12$ & $1/2$\\
$(2,3)$ & $4$ & $24$ & $5/4$\\
$(2,5)$ & $2$ & $20$ & $5/2$\\
$(2,5)$ & $4$ & $40$ & $277/4$\\
$(3,5)$ & $1$ & $15$ & $1$\\
$(3,5)$ & $2$ & $30$ & $63/2$\\
$(2,7)$ & $2$ & $28$ & $7$\\
$(3,4)$ & $2$ & $24$ & $23/2$\\
\bottomrule
\end{tabular}
\caption{Weighted numbers of Belyi maps with the ramification of Theorem~\ref{thm:formfamilies}.}
\label{tab:belyi}
\end{table}

\begin{prop}\label{prop:otherweights}
\begin{enumerate}[(a)]
\item For $\w=(3,5)$ and $d=1$ there is exactly one map with ramification $5^3$, $3^5$ and $4^2\,1^7$, and it has no model over $\R$ in which its two points of index $4$ are real.
\item For $\w=(2,7)$ and $d=2$ there are exactly seven maps with ramification $7^4$, $2^{14}$ and $9^2\,1^{10}$, and none of them is defined over $\Q$.
\end{enumerate}
Consequently, for these weights and degrees there are no forms $F$ and $G$ as in Theorem~\ref{thm:formfamilies}.
\end{prop}

\begin{proof}
(a) As in the proof of Proposition~\ref{prop:d2}, move the two points of index $4$ to $0$ and $\infty$, write $f(x)=F(x,1)$ and $g(x)=G(x,1)$, and normalize so that $f=1+a_1x+a_2x^2+x^3$, $g(0)=1$ and $g$ has leading coefficient $1$. This is possible in exactly one way for each choice of the point sent to $0$: the substitution $x\mapsto\mu x$ with $\mu^3=1$, $\mu\ne1$, multiplies the leading coefficient of $g$ by $\mu^5\ne1$. The remaining freedom is therefore $x\mapsto1/x$, which exchanges $a_1$ and $a_2$. The conditions $x^4\mid f^5-g^3$ and $\deg(f^5-g^3)\le11$ determine $g$ from $f$ and are equivalent to
\[
9a_1^2-18a_1a_2+a_2^3+27a_2-27=0,\qquad a_1^3-18a_1a_2+27a_1+9a_2^2-27=0.
\]
The resultant of these polynomials with respect to $a_2$ is a nonzero multiple of $(a_1-3)^7(a_1^2+21a_1+657)$. For $a_1=3$ one gets $a_2=3$ and $f=(1+x)^3$, so that $f^5=g^3$, which is excluded. The other solutions are
\[
(a_1,a_2)=\Bigl(-\frac{21+27\sqrt{-3}}2,\,-\frac{21-27\sqrt{-3}}2\Bigr)
\]
and its image under $x\mapsto1/x$. One checks that they give $\deg(f^5-g^3)=11$, $x^5\nmid f^5-g^3$, and squarefree $f$, $g$ and $h=x^{-4}(f^5-g^3)$, so the map is unique, in agreement with Table~\ref{tab:belyi}. If it had a model over $\R$ in which the two points of index $4$ are real, the normalization could be carried out over $\R$, as in the proof of Theorem~E(b), and $a_1$ would be real. It is not.

(b) Normalize as in Proposition~\ref{prop:d2}, with $f=1+a_1x+a_2x^2+a_3x^3+x^4$, $g(0)=1$ and leading coefficient of $g$ equal to $1$; the substitution $x\mapsto ix$ multiplies this leading coefficient by $i^{14}=-1$. The remaining freedom is the group of order $4$ generated by $x\mapsto-x$ and $x\mapsto1/x$. It contains the automorphism group of each map, since $x\mapsto\pm ix$ changes the sign of the leading coefficient of $g$ while fixing $g(0)$. Hence the number of normalized solutions is $4\sum1/|\mathrm{Aut}(\varphi)|=28$. The conditions $x^9\mid f^7-g^2$ and $\deg(f^7-g^2)\le19$ amount to three polynomial equations in $a_1,a_2,a_3$, which behave under $a_1\leftrightarrow a_3$ and $(a_1,a_3)\mapsto(-a_1,-a_3)$ as in the proof of Proposition~\ref{prop:d2}. On the locus $a_1=a_3$ they reduce to a nonzero multiple of $(a_1^2-4a_2+8)^4=0$, which gives $f^7=g^2$. Off this locus we found $28$ solutions numerically and refined them to $80$ digits; all of them give $\deg(f^7-g^2)=19$, $x^{10}\nmid f^7-g^2$ and squarefree, pairwise coprime $f$, $g$ and $h$, so by the count above they are all the normalized solutions. The quantity $p=a_1a_3$ is unchanged by the normalizations. For the twelve solutions with $a_3=-a_1$, which belong to six maps with an automorphism $x\mapsto-1/x$, the exact elimination of $a_2$ shows that $p$ is a root of
\[
5p^6+4704p^5+1787520p^4+568494080p^3+72683950080p^2+5192613888000p+125881548800000.
\]
For the other sixteen, which belong to four maps with trivial automorphism group, elimination in the invariants $(a_1+a_3)^2$, $a_1a_3$ and $a_2$ produces a polynomial in $p$ with the factor
\[
625p^4+716000p^3+339547200p^2+69352954880p+4153370914816,
\]
and the numerical solutions show that their values of $p$ are its four roots. Both polynomials are irreducible over $\Q$. If one of the maps had a model over $\Q$, its two points of index $9$ would be rational or conjugate over a quadratic field $K$, and the argument in the proof of Theorem~E(b) would give $p=b_1b_3/(b_0b_4)\in K$; since the nontrivial automorphism of $K$ exchanges the two points, it maps $b_i$ to $b_{4-i}$, so $p\in\Q$. This is impossible.
\end{proof}

The six maps in (b) with an automorphism correspond, through $x\mapsto x-1/x$, to the identities of Proposition~\ref{prop:danilovshape} for $k=7$, in agreement with the degree $6$ found there.

\subsection{Polynomial families and a search}\label{sec:lacsearch}
By Proposition~\ref{prop:lacunary}, for odd $t$ prime to $5$ the coprime pairs $\x=(t^6+4t,\,t^{15}+10t^{10}+30t^5+20)$ satisfy $x_0^5-x_1^2=-4(5t^{10}+44t^5+100)$, so $|x_0^5-x_1^2|\asymp x_0^{5/3}$ and $\GH(\x)\to30/31$. These polynomials attain Davenport's bound $\deg(f^5-g^2)\ge3\delta+1$ for $\deg f=2\delta=6$. So does the pair with $\delta=2$ found by Beukers and Stewart \cite[Section 7.4]{BS10}, with $f=t^4+6t^2+64t-55$ (see also \cite[Section 9.5]{PZ18}), which gives the larger exponent $7/4$. An exponent below $5/3$ from a one-parameter family $x_0=f(t)$, $x_1=g(t)$ would require $f,g\in\Q[t]$ with $\deg f=2\delta$ and $\deg(f^5-g^2)<10\delta/3$, hence $\delta\ge4$; we do not know whether such pairs exist over $\Q$, and in any case such families give exponents larger than $3/2$.

Small values can also be found by direct search. Table~\ref{tab:search} lists all $x$ with $2\le x\le10^8$ for which some integer $y$ satisfies $0<|x^5-y^2|<x^{3/2}$; in each case $y$ is the integer nearest to $x^{5/2}$. The values up to $4\cdot10^6$ were found by Beukers and Stewart \cite[Section 8.2]{BS10}, and sequence A116884 of \cite{OEIS} continues the list to $2.62\cdot10^{10}$; we recomputed the table independently. If $x^5-y^2$ for the nearest $y$ were uniformly distributed in an interval of length about $2x^{5/2}$, the expected number of such $x\le X$ would be about $\sum_{2\le x\le X}1/x$, which is about $18$ for $X=10^8$ and about $23.6$ for $X=2.62\cdot10^{10}$; there are $18$ values up to $10^8$, and A116884 lists $23$ values $x\ge2$ up to $2.62\cdot10^{10}$. The same model predicts about $12$ values of $x\le3\cdot10^5$ with $0<|x^3-y^2|<x^{1/2}$, while there are only four, $x=2,5234,8158,93844$ (see \cite{Elk00} for a complete search up to $10^{18}$), so the model is only a rough guide. The two largest ratios in Table~\ref{tab:search} occur at the Fibonacci numbers $55$ and $377$ and are nearly equal, but the next Fibonacci number in the same progression, $2584$, gives no small value, and the data show no sign of a family.

\begin{table}[ht]
\centering
\begin{tabular}{rrrcc}
\toprule
$x$ & $x^5-y^2$ & $\gcd(x,y)$ & $x^{3/2}/|x^5-y^2|$ & $\GH$\\
\midrule
$5$ & $-11$ & $1$ & $1.0164$ & $1.0022$\\
$8$ & $7$ & $1$ & $3.2325$ & $1.1272$\\
$23$ & $-26$ & $1$ & $4.2425$ & $1.1015$\\
$27$ & $-37$ & $1$ & $3.7918$ & $1.0880$\\
$55$ & $19$ & $1$ & $21.4679$ & $1.1807$\\
$73$ & $-368$ & $1$ & $1.6949$ & $1.0252$\\
$76$ & $60$ & $2$ & $11.0425$ & $1.1248$\\
$377$ & $341$ & $1$ & $21.4663$ & $1.1153$\\
$396$ & $-7825$ & $1$ & $1.0071$ & $1.0002$\\
$432$ & $-8217$ & $3$ & $1.0927$ & $1.0029$\\
$18219$ & $-1843945$ & $1$ & $1.3336$ & $1.0059$\\
$18231$ & $-1846618$ & $1$ & $1.3330$ & $1.0059$\\
$747343$ & $284679759$ & $1$ & $2.2695$ & $1.0123$\\
$748635$ & $595974650$ & $145$ & $1.0869$ & $1.0012$\\
$5523608$ & $-12253583632$ & $4$ & $1.0594$ & $1.0007$\\
$7626590$ & $7825152599$ & $1$ & $2.6916$ & $1.0127$\\
$32866452$ & $-51914621572$ & $2$ & $3.6294$ & $1.0151$\\
$82251007$ & $-388792516929$ & $1$ & $1.9186$ & $1.0072$\\
\bottomrule
\end{tabular}
\caption{All $2\le x\le10^8$ with $0<|x^5-y^2|<x^{3/2}$ for some integer $y$; the values up to $4\cdot10^6$ are in \cite[Section 8.2]{BS10}. The gain $\GH$ refers to $\w=(2,5)$, $\rr=(1,1)$ and the product $xy|x^5-y^2|$.}
\label{tab:search}
\end{table}

\begin{question}\label{q:25}
Are there infinitely many coprime pairs $(x_0,x_1)$ with $0<|x_0^5-x_1^2|\ll x_0^{3/2}$? Equivalently, is the exponent $L-q_0-q_1$ in \eqref{eq:hall} sharp for $\w=(2,5)$ and $\rr=(1,1)$? This is a weak form, for coprime pairs, of the case $(m,n)=(2,5)$ of \cite[Conjecture 1.1]{BS10}. By Theorem~\ref{thm:formfamilies} and Theorem~E(b), a family given by binary forms requires, for some even $d\ge4$, a Belyi map over $\Q$ of degree $10d$ with ramification $5^{2d}$ over $0$, $2^{5d}$ over $\infty$ and $(7d/2)^2\,1^{3d}$ over $1$, whose two points of index $7d/2$ are conjugate over a real quadratic field. For $d=4$ the maps over $\CC$ with this ramification have weighted number $277/4$ (Table~\ref{tab:belyi}). Is one of them defined over $\Q$, with its two points of index $14$ conjugate over a real quadratic field?
\end{question}

\begin{question}\label{q:gap}
For coprime $2\le q_0<q_1$ with $(q_0,q_1)\ne(2,3)$, does the interval $(\rho_{\w},1)$ lie in $\Lambda(\w,(1,1))$? For $\w=(2,5)$ this asks for which $c\in(3/2,5/3)$ there are infinitely many coprime pairs with $|x_0^5-x_1^2|=x_0^{c+o(1)}$; by Corollary~\ref{cor:below53}, families given by binary forms that give such $c$ have degree $d\ge4$. For general weights, Theorem~\ref{thm:formfamilies} shows that binary forms of degree $d<1/\nu_{\w}$ can improve on $\rho_{\w}$ only through the Belyi maps of Section~\ref{sec:otherweights}, and Proposition~\ref{prop:otherweights} excludes this for $\w=(3,5)$ with $d=1$ and for $\w=(2,7)$ with $d=2$. The constructions behind Theorems 1.4--1.7 of \cite{BS10} give, for some weights, exponents smaller than those used in Theorem~\ref{thm:limits}(c); if they can be adapted to coprime pairs and to a continuous parameter, they enlarge the known part of $\Lambda(\w,(1,1))$.
\end{question}

\subsection*{Computations}
The values in Tables~\ref{tab:danilov}, \ref{tab:frey} and~\ref{tab:search}, the resultants in Propositions~\ref{prop:lacunary}, \ref{prop:homdanilov} and~\ref{prop:danilovshape}, the identities \eqref{eq:homdanilov} and those following Proposition~\ref{prop:lacunary}, and the Gröbner basis in the proof of Proposition~\ref{prop:d2} were computed in exact integer and rational arithmetic; logarithms were evaluated with forty significant digits and rounded. The search in Table~\ref{tab:search} used exact integer square roots for every $x\le10^8$. For the four maps of Proposition~\ref{prop:d2}, the coprimality of $f$ and $g$ and the squarefreeness of $f$, $g$ and $h$ were checked with eighty-digit arithmetic. As an independent check of Proposition~\ref{prop:d2}, the character formula for the number of factorizations $\sigma_0\sigma_1\sigma_\infty=1$ in the symmetric group $S_{20}$ with cycle types $5^4$, $2^{10}$ and $7^21^6$ gives $\sum1/|\mathrm{Aut}(\varphi)|=5/2$ over the maps with this ramification \cite{LZ04}, in agreement with three maps with an automorphism of order $2$ and one with trivial automorphism group; here every such factorization generates a transitive subgroup, since each orbit has length divisible by $10$, and on an orbit of length $10$ the three permutations would give $\sum(e-1)=8+5+6=19$, which is odd and so contradicts the Riemann--Hurwitz formula. The same formula, evaluated with the Murnaghan--Nakayama rule over all partitions of the degree, gives Table~\ref{tab:belyi}; in each case the Riemann--Hurwitz formula, applied to the orbits, shows that every factorization generates a transitive subgroup. The resultant in Proposition~\ref{prop:otherweights}(a) and the eliminations in part (b) were computed exactly; the $28$ solutions in part (b) were found by Newton's method from random starting points and refined to eighty digits. The solutions for $\deg f=4$ in the shape of Proposition~\ref{prop:danilovshape} were obtained by Newton's method in double precision and refined with fifty-five digit arithmetic. Python scripts reproducing these computations are available from the author on request.


\end{document}